\documentclass{article}
\input{glyphtounicode}
\usepackage[utf8]{inputenc}
\usepackage[T1]{fontenc}
\usepackage{lmodern}
\usepackage{authblk}
\usepackage{setspace}
\usepackage[margin=1.25in]{geometry}
\usepackage{amsmath,amssymb,amsthm}
\usepackage{xcolor}
\usepackage{booktabs,array,tabularx,longtable}
\usepackage{graphicx}
\usepackage{caption}
\usepackage{placeins}
\usepackage[linesnumbered,ruled,vlined]{algorithm2e}
\usepackage{natbib}
\usepackage[hidelinks]{hyperref}

\usepackage{tikz}
\usetikzlibrary{decorations.pathreplacing}
\usepackage{threeparttable}

\allowdisplaybreaks[1]
\theoremstyle{plain}
\newtheorem{proposition}{Proposition}
\theoremstyle{remark}

\newcommand{\bn}{\boldsymbol n}
\newcommand{\bs}{\boldsymbol s}
\newcommand{\bmm}{\boldsymbol m}
\newcommand{\ind}{\mathbf 1}
\newcommand{\yhat}{\widehat y}
\newcommand{\cbar}{\overline c}

\title{No room at the parcel locker? Multi-period vehicle routing with stochastic pickup times}
\author[1]{Ze Zhou}
\author[1]{Balázs Kulcsár}
\affil[1]{Department of Electrical Engineering, Chalmers University of Technology, Gothenburg, Sweden.}
\date{}
\hypersetup{pdftitle={No room at the parcel locker? Multi-period vehicle routing with stochastic pickup times},pdfauthor={Ze Zhou, Bal\'azs Kulcs\'ar}}

\begin{document}
\maketitle

\begin{abstract}
Parcel lockers consolidate last-mile deliveries, but a compartment remains occupied until the customer collects the parcel, and the collection time is uncertain. Deposits made on one day may therefore restrict the capacity available on later days. We study the multi-period vehicle routing problem with lockers and stochastic pickup times, in which customers on a prescribed delivery day are either served at home or assigned to eligible lockers. Routes and assignments are determined before pickup times are observed, and a joint chance constraint bounds the probability of locker overflow over an extended horizon. Under unit parcel demands and independent, identically distributed dwell times, we prove that each locker's reliability depends only on its daily deposit counts and that joint reliability factorises across lockers. A finite dynamic program evaluates the resulting occupancy probabilities exactly, and a logarithmic transformation turns the joint chance constraint into a single linear risk-budget constraint over precomputed deposit trajectories. This yields a compact mixed-integer formulation of the true chance-constrained problem and an equivalent route-based reformulation whose columns specify a vehicle tour together with its complete daily locker deposits; both are strengthened by an assignment-level convex hull. The exact solution approach combines column generation with a deterministic resource-constrained pricing problem, reduced-cost column completion, and integer optimisation with exact reliability certification. On 40 instances with 40--60 customers and four or six lockers, the route-based method certifies optimality for all instances within a 3,600-second limit, compared with 17 for the compact formulation solved by a commercial solver, and reduces the aggregate capped computing time by 89.4\%, at the price of higher memory use. 

\end{abstract}


\section{Introduction}
\label{sec:introduction}

Parcel lockers have become a standard component of last-mile delivery networks. By consolidating several parcels at one shared location, a locker reduces the number of addresses that a vehicle must visit and removes the risk of a failed home delivery; in Sweden, pickup points and parcel lockers already account for about three quarters of all parcel deliveries \citep{vakulenko2023parcel}. Each parcel locker contains multiple separate compartments, with each deposited parcel occupying one compartment until the customer collects it. The time between deposit and collection, referred to as the parcel's dwell time, is uncertain. Predicting these dwell times is central to locker capacity management in practice \citep{sethuraman2024capacity}. Because parcels delivered on one day may still occupy compartments on the following days, the routing and assignment decisions of successive delivery days are coupled through a stochastic occupancy process, and a plan that treats each day in isolation may overflow the lockers with a probability far higher than intended.

This paper studies the multi-period vehicle routing problem with lockers and stochastic pickup times (MP-VRPL-SPT). Over a planning horizon of several delivery days, each customer requests one parcel on a prescribed day and can be served either at home within a service time window or through one of a set of eligible lockers. The operator selects all customer assignments and all daily vehicle routes before observing the pickup times. Locker occupancy is evaluated at specified daily time points, termed capacity checkpoints. Note that checkpoints are daily observations of whether a locker exceeds its capacity. Specifically, at each checkpoint, we check whether the number of occupied compartments plus newly assigned parcels exceeds the locker’s capacity. Vehicle capacity and time windows are deterministic requirements, whereas locker capacity is governed by a joint chance constraint: the probability that all lockers respect their available capacities at all capacity checkpoints must be at least a prescribed reliability level. The objective is to minimise the total routing and assignment cost. The problem is of the here-and-now type: the plan is executed as selected, so the question is the reliability of a planned schedule rather than its subsequent adaptation.

The main difficulty is that the joint chance constraint couples individual assignment decisions, daily routes and a multi-day occupancy process. The standard computational approach to such constraints is sample average approximation (SAA), in which the random dwell times are replaced by a finite sample of scenarios and each scenario receives a big-$M$ constraint that may be violated in at most a prescribed fraction of the scenarios \citep{luedtke2008sample,pagnoncelli2009sample}. Applied to the MP-VRPL-SPT, this approach has two drawbacks. First, it solves an approximation whose optimal value and feasible set depend on the sample, so that a plan that is feasible for the sampled problem may violate the true reliability requirement. Second, in a realised sample the customers are no longer interchangeable: the sampled problem can exploit which customers happened to draw short dwell times, and its linear relaxation is weak because of the big-$M$ structure. Our starting point is the observation that, under a common independent dwell-time distribution and unit parcel demands, the customers assigned to a locker on a given day are statistically exchangeable. The reliability of a locker therefore depends on its assignments only through the number of parcels deposited on each day, and the joint reliability of all lockers factorises across lockers. This allows the chance constraint to be evaluated exactly and represented by a single linear risk-budget constraint over precomputed deposit trajectories, while individual assignments remain explicit decisions.

Building on this representation, we develop two equivalent formulations and an exact solution method. The compact formulation describes daily routes by arc variables and can be handed to a general-purpose mixed-integer solver. The route-based formulation represents each feasible daily tour, together with the complete deposit it makes at every visited locker, as a column, and coordinates these columns with the assignment and trajectory decisions in a master problem. Because the pickup uncertainty enters only through the master problem, the pricing problem is a deterministic resource-constrained shortest-path problem with the same structure as that of the vehicle routing problem with time windows. Column generation solves the linear relaxation; a valid full-model dual bound and a reduced-cost completion rule then identify every column that can participate in a solution at least as good as the incumbent, and integer optimisation over this completed pool certifies global optimality.

The contributions of the paper are as follows.
\begin{itemize}
 \item We prove that, under the stated assumptions, daily deposit counts are sufficient statistics for locker reliability and that the joint reliability is the product of the locker reliabilities. A finite dynamic program over delivery cohorts evaluates each locker's all-checkpoint reliability exactly, and a logarithmic transformation converts the joint chance constraint into a linear risk budget over a finite menu of admissible deposit trajectories. The result is an exact mixed-integer formulation of the chance-constrained problem itself rather than of a sampled approximation.
 \item We derive an equivalent route-based formulation in which each column specifies a vehicle tour and its complete daily locker deposits, and we establish an assignment-level convex-hull description that links individual assignments to deposit levels in both formulations.
 \item We develop a tailored exact solution approach combining column generation, valid dual bounds, reduced-cost column completion and integer optimisation. A completion certificate accounts for the bounds on explicit master variables and guarantees that the retained route pool preserves an optimal solution.
 \item We report computational results on 40 benchmark-derived instances. The route-based method certifies optimality in all cases, compared with 17 for the compact formulation, and reduces aggregate capped computing time by 89.4\%, albeit with higher memory use. Model comparisons show that simplifying stochastic carry-over can cause substantial reliability losses. Sensitivity analyses and stress tests further examine model behaviour and the algorithm’s computational limits.

\end{itemize}

The remainder of the paper is organised as follows. Section~\ref{sec:related-work} reviews the related literature. Section~\ref{sec:cp-model} defines the problem, establishes the count representation of joint reliability and presents the compact probability formulation. Section~\ref{sec:mp-method} develops the route-based formulation and the exact solution approach. Section~\ref{sec:experiments} reports the computational study, and Section~\ref{sec:conclusions} concludes the paper.

\section{Related literature}
\label{sec:related-work}

The MP-VRPL-SPT lies at the intersection of three research streams: vehicle routing with alternative delivery locations, locker capacity under uncertain pickup behaviour, and exact route-based optimisation. We review each stream and position our contribution.

\subsection{Vehicle routing with parcel lockers and alternative delivery locations}

Out-of-home delivery introduces an assignment decision into vehicle routing: each parcel may be delivered to the customer's address or to a compatible shared location, a setting recently reviewed by \citet{janinhoff2024review}. \citet{zhou2018multidepot} integrate intermediate pickup facilities into a multi-depot two-echelon routing model without time slots or pricing and solve it with a hybrid genetic algorithm. \citet{dumez2021delivery} define the vehicle routing problem with delivery options, in which each customer specifies several locations and time windows with preference levels and shared locations have limited capacity, and solve it with a large neighbourhood search. \citet{tilk2021last} solve this class of problems exactly by branch-price-and-cut, including locker capacities and a minimum service level with respect to customer preferences.

Several studies focus on lockers. \citet{mancini2021locations} introduce the vehicle routing problem with private and shared delivery locations, with home-only, locker-only and flexible customers, capacitated lockers and a compensation for each locker delivery; they propose a mixed-integer formulation and matheuristics based on large neighbourhood search. \citet{buzzega2023lockers} introduce the vehicle routing problem with lockers and time windows, in which both vehicles and lockers are capacitated, and develop mixed-integer formulations, valid inequalities and a branch-and-cut algorithm. The exact work closest to ours is that of \citet{oliveira2026lockers}, who develop branch-cut-and-price algorithms for both problems. In their first formulation, a column carries a route together with its customer-to-locker assignments; in the second, a route carries only the load delivered to each visited locker, and the assignments are generated separately and linked to the routes in the master problem. The second formulation performs better, and our model follows its separation of routing and assignment decisions.

Customer choice and pricing have also been integrated into these settings. \citet{lin2022profit} study locker location under a threshold Luce choice model. \citet{janinhoff2023stochastic} propose a two-stage stochastic location-routing model with delivery options and customer choice, \citet{galiullina2024demand} steer customers towards pickup points through incentives whose acceptance is uncertain, \citet{akkerman2025learning} learn the dynamic selection and pricing of out-of-home options, and \citet{zhou2026flexible} jointly optimise time-slot and location offerings and their prices under stochastic customer behaviour. Furthermore, \citet{zhou2026assortment} use approximate dynamic programming to select and price the home-delivery time slots and locker options offered to sequentially arriving customers, and find that the value of dynamic pricing depends on which options are displayed to each customer. These studies address uncertainty in customer arrivals and delivery choices; in our problem, the carrier assigns parcels to locations, and the uncertainty concerns when customers collect them.

Where these routing models include locker capacity, they treat it as a deterministic limit on the parcels delivered on a single day; even the multi-period location-routing model of \citet{grabenschweiger2022multi} keeps the number of free slots constant across periods, assuming that deposits and pickups balance on average. In the multi-period setting considered here, the deposit made on one day determines, through the uncertain pickup times, the capacity available on later days, so the daily routing problems must be coordinated with the reliability of the entire occupancy path of each locker.

\subsection{Uncertain pickup times and chance-constrained locker capacity}

Uncertain pickup behaviour determines how much locker capacity can be committed in advance. \citet{sethuraman2024capacity} describe a capacity-management system deployed for Amazon Locker that predicts parcel dwell times to reserve capacity for different shipping options, which motivates modelling occupancy beyond the delivery day. \citet{raviv2023service} derives the expected numbers of rejected and postponed parcels from the occupancy dynamics of a single service point and uses them to decide service-point locations and capacities. \citet{sailer2026dynamic} decide dynamically whether a single locker is offered as a delivery option, hedging against all pickup realisations and relaxing this conservatism through overbooking, and \citet{mancini2026stochastic} study a dynamic locker-assignment problem with sequential order arrivals, acceptance decisions and uncertain pickup times, solved with a classifier trained on solutions of a deterministic model. None of these studies optimises vehicle routes, and the dynamic ones differ from ours in their information structure: here, demand and delivery days are known when the plan is selected, and the plan remains fixed during execution.

We express the capacity requirement as a joint probabilistic constraint in the sense of \citet{prekopa1970probabilistic}. In vehicle routing, \citet{laporte1992stochastic} develop chance-constrained and recourse formulations for stochastic travel and service times, together with an exact branch-and-cut algorithm, and \citet{dinh2018exact} solve a chance-constrained problem with stochastic demands by branch-and-cut-and-price. In both, the probabilistic requirement concerns individual routes, through route duration or vehicle load. In our problem, the occupancy of a locker aggregates deposits made by different routes on different days, so the requirement couples columns and must be enforced in the master problem.

Because joint chance constraints generally define non-convex feasible regions \citep{luedtke2010integer} and the probability rarely has a closed form, a widely used approach replaces the distribution by a finite sample, whose statistical properties are established by \citet{luedtke2008sample} and \citet{pagnoncelli2009sample}. The resulting big-$M$ mixed-integer formulations, with one binary variable per scenario, can be strengthened by mixing inequalities \citep{luedtke2010integer,kucukyavuz2012mixing}, and specialised methods exist for chance-constrained packing problems \citep{song2014chance}. Our approach differs in that it does not sample. Under a common independent dwell-time law, the assigned parcels are exchangeable within each delivery cohort, so the occupancy path of a locker depends only on its daily deposit counts. This structure permits the exact evaluation of the joint probability by a finite dynamic program and its representation by a single linear risk budget. Appendix~\ref{app:saa} provides the sample-based formulation for settings in which the exchangeability assumption fails.

\subsection{Exact route-based optimisation}

Route-based formulations follow the decomposition principle of \citet{dantzig1960decomposition}. For the vehicle routing problem with time windows, \citet{desrochers1992optimization} solve the linear relaxation of the set-partitioning formulation by column generation with a resource-constrained shortest-path pricing problem and embed it in a branch-and-bound algorithm; \citet{barnhart1998branch} formalise this branch-and-price framework, and \citet{lubbecke2005selected} review its key issues. Elementary pricing is addressed by \citet{feillet2004exact}, and the ng-route relaxation of \citet{baldacci2011routes} is now widely used in pricing. \citet{costa2019exact} survey the branch-price-and-cut methods that form the current state of the art, and \citet{pessoa2020generic} provide a generic solver for this class of problems.

In the branch-price-and-cut algorithm of \citet{desaulniers2016branch} for inventory routing, a column specifies the quantities delivered along a route, and the master problem tracks inventories across periods. In our setting, a column specifies the complete daily deposit at each visited locker, and the master problem links these quantities to individual assignments and to the reliability trajectories; the days are coupled not by an inventory balance but by the joint probability that no locker overflows.

Column generation alone establishes only a linear-relaxation bound. \citet{baldacci2008exact} use a near-optimal dual solution, obtained by dual ascent, to generate a reduced problem containing only the routes whose reduced cost is smaller than the gap between an upper and a lower bound, which an integer programming solver then solves; \citet{baldacci2011routes} extend this approach to the vehicle routing problem with time windows. We extend this reduced-cost principle to a master problem that also contains explicit bounded assignment and trajectory variables, whose reduced costs enter the bound through their box constraints, and establish a completion certificate that remains valid for a non-optimal dual vector. The combination of exact occupancy reliability, route generation with complete locker deposits and this certificate constitutes the methodological contribution of the paper.

\section{Problem description and chance-constrained formulation}
\label{sec:cp-model}
This section defines the MP-VRPL-SPT and develops an exact mixed-integer formulation of its joint chance constraint. The key step is to separate the deterministic routing requirements from the stochastic occupancy of the lockers.  Table~\ref{tab:notation} in Appendix~\ref{app:notation} summarises the notation.

\begin{figure}[tbp]
\centering
\includegraphics[width=\linewidth]{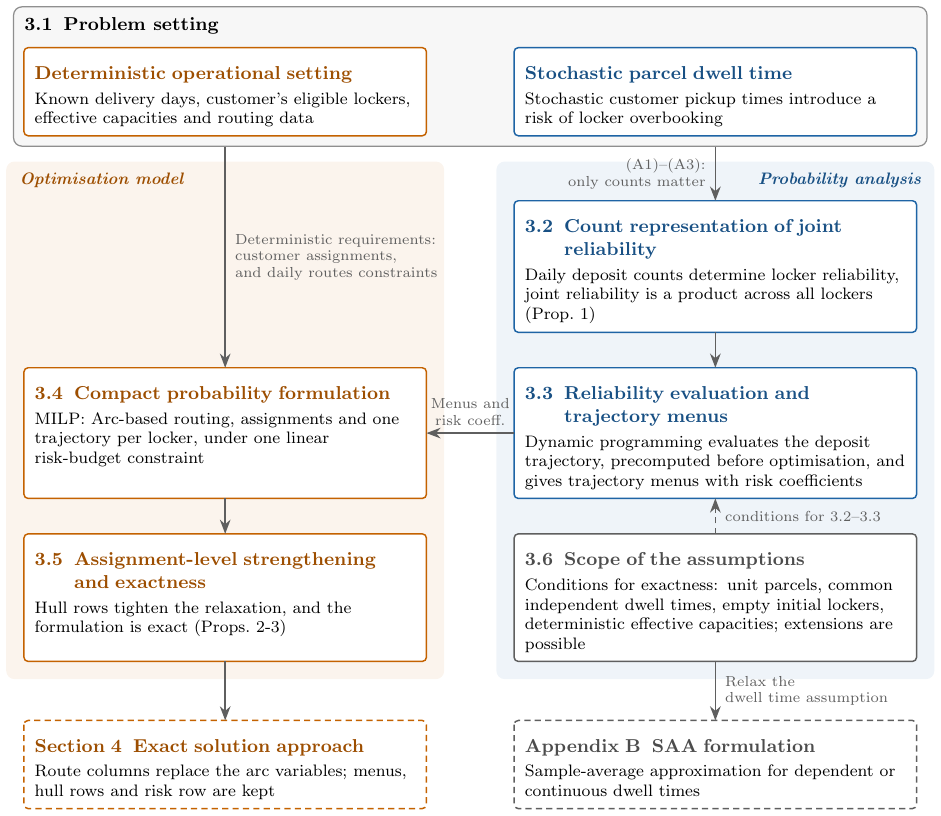}
\caption{Overview of the modelling framework for the MP-VRPL-SPT.}
\label{fig:framework}
\end{figure}

Figure~\ref{fig:framework} outlines the modelling framework and the connections between its components. Starting from the operational setting and stochastic pickup times defined in Section~\ref{subsec:problem}, Section~\ref{subsec:cp-count} expresses joint locker reliability through daily deposit counts and the product of locker-specific reliabilities. Section~\ref{subsec:cp-dp} evaluates deposit trajectories using a finite cohort dynamic program and constructs trajectory menus with risk coefficients. Section~\ref{subsec:cp-milp} integrates these precomputed inputs with deterministic routing and assignment requirements in a compact MILP with a shared linear risk budget. Section~\ref{subsec:cp-hull} strengthens the assignment–deposit links and establishes exactness, while Section~\ref{subsec:scope} discusses the assumptions and possible extensions. The resulting formulation supports the route-based exact method in Section~\ref{sec:mp-method}; Appendix~\ref{app:saa} provides an SAA alternative for more general pickup-time models.

\subsection{Problem setting}
\label{subsec:problem}

Let $\mathcal T=\{1,\ldots,T\}$ be the set of delivery days, $\mathcal C$ the set of customers and $\mathcal L$ the set of lockers. Customer $i$ requests one parcel on a prescribed delivery day $\delta_i\in\mathcal T$, and $\mathcal C_t=\{i\in\mathcal C:\delta_i=t\}$ is the day-$t$ cohort. The eligible customer--locker pairs form $\mathcal E\subseteq\mathcal C\times\mathcal L$; we write $\mathcal L_i=\{\ell:(i,\ell)\in\mathcal E\}$ for the lockers eligible for customer $i$ and $\mathcal I_{t\ell}=\{i\in\mathcal C_t:(i,\ell)\in\mathcal E\}$ for the day-$t$ customers eligible for locker $\ell$. On day $t$, the routing graph has node set $\mathcal V_t=\{0\}\cup\mathcal C_t\cup\mathcal L$, where $0$ denotes the depot, and arc set $\mathcal A_t\subseteq\{(i,j)\in\mathcal V_t^2:i\ne j\}$; $\Gamma_t^+(v)$ and $\Gamma_t^-(v)$ denote the successors and predecessors of node $v$. Node $v$ has a service-start window $[a_v,b_v]$ and a service duration $\sigma_v$, and the depot operates during $[a_0,b_0]$. Arc $(i,j)$ has a traversal cost $c_{ij}$ and a travel time $\theta_{ij}$. Assigning customer $i$ to an eligible locker $\ell$ costs $f_{i\ell}$.

Locker capacity is monitored at the checkpoints $\mathcal H=\{1,\ldots,H\}$. Locker $\ell$ has $\overline C_\ell\in\mathbb Z^{+}$ physical compartments, of which $r_{\ell h}\in\{0,\ldots,\overline C_\ell\}$ are known to be unavailable at checkpoint $h$, for instance because they are reserved for other services. Its effective capacity is
\begin{equation}
 C_{\ell h}=\overline C_\ell-r_{\ell h}\ge0,\qquad \ell\in\mathcal L,\ h\in\mathcal H.
 \label{eq:cp-effective-capacity}
\end{equation}

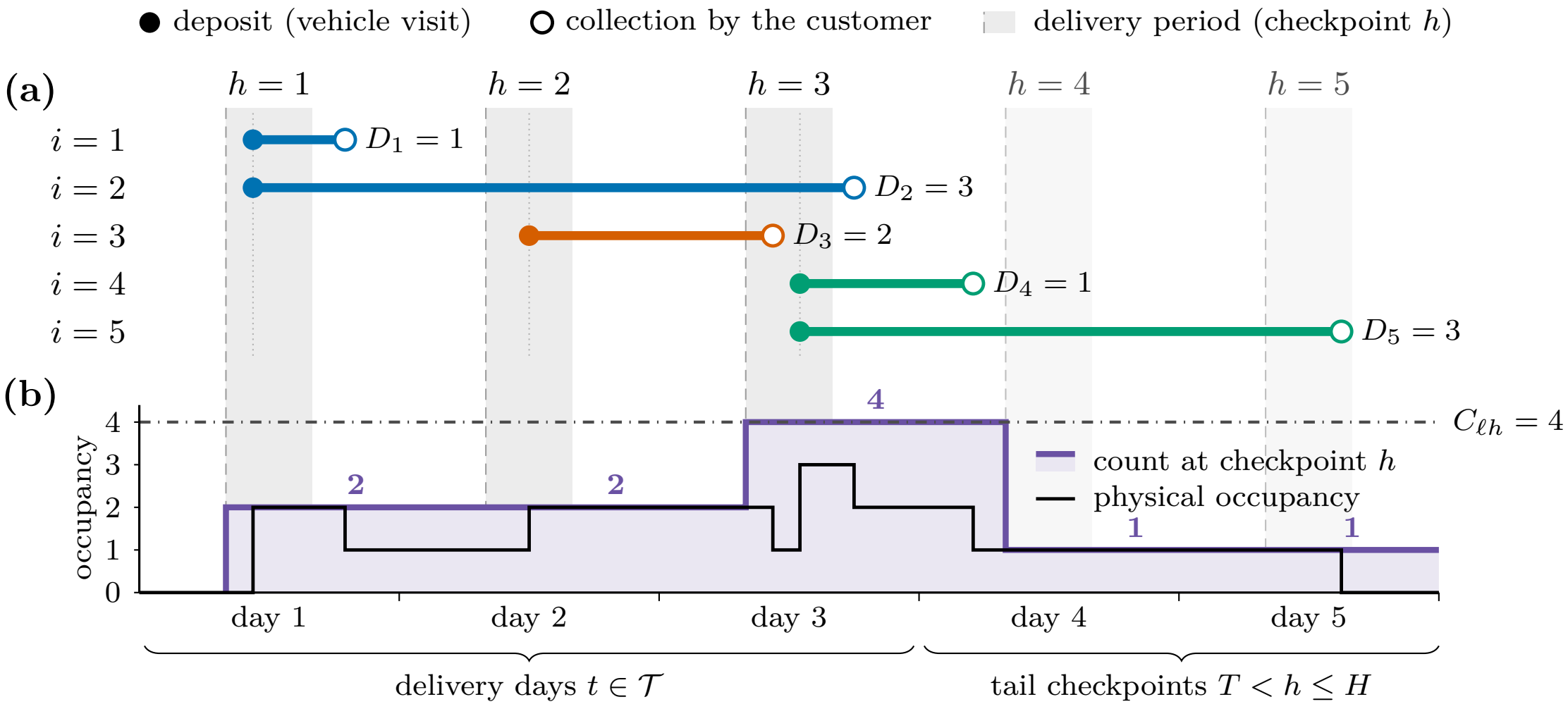
\begin{figure}[tbp]
\centering
\definecolor{cohortA}{HTML}{0072B2}%
\definecolor{cohortB}{HTML}{D55E00}%
\definecolor{cohortC}{HTML}{009E73}%
\definecolor{envelope}{HTML}{6A51A3}%
\begin{tikzpicture}[x=0.16\linewidth, y=1cm, font=\small,
    life/.style={line width=2.4pt},
    dep/.style={circle, fill, inner sep=0pt, minimum size=5.5pt},
    col/.style={circle, draw, fill=white, line width=0.9pt, inner sep=0pt, minimum size=5.5pt},
    dlab/.style={right, font=\footnotesize, inner sep=2pt, xshift=3pt}]
  \def\yb{-4.25}%
  \def\u{0.4}%
  \foreach \d in {1,2,3}{
    \fill[gray!15] ({\d-1+1/3},0.3) rectangle ({\d-1+2/3},\yb);
    \draw[gray!75, densely dashed] ({\d-1+1/3},0.3) -- ({\d-1+1/3},\yb);
    \node[above] at ({\d-1+1/2},0.3) {$h=\d$};
  }
  \foreach \d in {4,5}{
    \fill[gray!6] ({\d-1+1/3},0.3) rectangle ({\d-1+2/3},\yb);
    \draw[gray!50, densely dashed] ({\d-1+1/3},0.3) -- ({\d-1+1/3},\yb);
    \node[above, gray!60!black] at ({\d-1+1/2},0.3) {$h=\d$};
  }
  \node[dep, black] at (0.04,1.1) {};
  \node[anchor=west, font=\footnotesize] at (0.08,1.1) {deposit (vehicle visit)};
  \node[col, draw=black] at (1.55,1.1) {};
  \node[anchor=west, font=\footnotesize] at (1.59,1.1) {collection by the customer};
  \fill[gray!15] (3.25,1.0) rectangle (3.37,1.2);
  \draw[gray!75, densely dashed] (3.25,1.0) -- (3.25,1.2);
  \node[anchor=west, font=\footnotesize] at (3.39,1.1) {delivery period (checkpoint $h$)};
  \node[font=\bfseries] at (-0.42,0.45) {(a)};
  \foreach \v in {0.4375,1.5,2.5417}{
    \draw[gray!60, densely dotted] (\v,0.25) -- (\v,-2.05);
  }
  \node[left] at (0,0) {$i=1$};
  \draw[life, cohortA] (0.4375,0) -- (0.7917,0);
  \node[dep, cohortA] at (0.4375,0) {};
  \node[col, draw=cohortA] at (0.7917,0) {};
  \node[dlab] at (0.7917,0) {$D_1=1$};
  \node[left] at (0,-0.45) {$i=2$};
  \draw[life, cohortA] (0.4375,-0.45) -- (2.75,-0.45);
  \node[dep, cohortA] at (0.4375,-0.45) {};
  \node[col, draw=cohortA] at (2.75,-0.45) {};
  \node[dlab] at (2.75,-0.45) {$D_2=3$};
  \node[left] at (0,-0.9) {$i=3$};
  \draw[life, cohortB] (1.5,-0.9) -- (2.4375,-0.9);
  \node[dep, cohortB] at (1.5,-0.9) {};
  \node[col, draw=cohortB] at (2.4375,-0.9) {};
  \node[dlab] at (2.4375,-0.9) {$D_3=2$};
  \node[left] at (0,-1.35) {$i=4$};
  \draw[life, cohortC] (2.5417,-1.35) -- (3.2083,-1.35);
  \node[dep, cohortC] at (2.5417,-1.35) {};
  \node[col, draw=cohortC] at (3.2083,-1.35) {};
  \node[dlab] at (3.2083,-1.35) {$D_4=1$};
  \node[left] at (0,-1.8) {$i=5$};
  \draw[life, cohortC] (2.5417,-1.8) -- (4.625,-1.8);
  \node[dep, cohortC] at (2.5417,-1.8) {};
  \node[col, draw=cohortC] at (4.625,-1.8) {};
  \node[dlab] at (4.625,-1.8) {$D_5=3$};
  \node[font=\bfseries] at (-0.42,{\yb+4.6*\u}) {(b)};
  \fill[envelope!14] (1/3,\yb) -- (1/3,{\yb+2*\u}) -- (7/3,{\yb+2*\u}) -- (7/3,{\yb+4*\u})
      -- (10/3,{\yb+4*\u}) -- (10/3,{\yb+\u}) -- (5,{\yb+\u}) -- (5,\yb) -- cycle;
  \draw[envelope, line width=1.6pt] (1/3,\yb) -- (1/3,{\yb+2*\u}) -- (7/3,{\yb+2*\u}) -- (7/3,{\yb+4*\u})
      -- (10/3,{\yb+4*\u}) -- (10/3,{\yb+\u}) -- (5,{\yb+\u});
  \draw[black, line width=0.9pt] (0,\yb) -- (0.4375,\yb) -- (0.4375,{\yb+2*\u}) -- (0.7917,{\yb+2*\u})
      -- (0.7917,{\yb+\u}) -- (1.5,{\yb+\u}) -- (1.5,{\yb+2*\u}) -- (2.4375,{\yb+2*\u})
      -- (2.4375,{\yb+\u}) -- (2.5417,{\yb+\u}) -- (2.5417,{\yb+3*\u}) -- (2.75,{\yb+3*\u})
      -- (2.75,{\yb+2*\u}) -- (3.2083,{\yb+2*\u}) -- (3.2083,{\yb+\u}) -- (4.625,{\yb+\u})
      -- (4.625,\yb) -- (5,\yb);
  \draw[black!70, dash dot, line width=0.8pt] (0,{\yb+4*\u}) -- (5,{\yb+4*\u})
      node[right, font=\footnotesize, black] {$C_{\ell h}=4$};
  \foreach \x/\n/\k in {0.8333/2/2, 1.8333/2/2, 2.8333/4/4, 3.8333/1/1, 4.6667/1/1}{
    \node[above, font=\footnotesize\bfseries, text=envelope] at (\x,{\yb+\k*\u}) {\n};
  }
  \draw[line width=0.6pt] (0,\yb) -- (5,\yb);
  \draw[line width=0.6pt] (0,\yb) -- (0,{\yb+4.4*\u});
  \foreach \k in {0,...,4}{
    \draw (0,{\yb+\k*\u}) -- (-0.02,{\yb+\k*\u}) node[left, font=\footnotesize] {\k};
  }
  \node[rotate=90, font=\footnotesize] at (-0.2,{\yb+2*\u}) {occupancy};
  \foreach \d in {1,...,5}{
    \draw (\d,\yb) -- (\d,{\yb-0.08});
    \node[below, font=\footnotesize] at ({\d-1/2},\yb) {day \d};
  }
  \fill[envelope!14] (3.45,{\yb+2.85*\u}) rectangle (3.6,{\yb+3.25*\u});
  \draw[envelope, line width=1.6pt] (3.45,{\yb+3.25*\u}) -- (3.6,{\yb+3.25*\u});
  \node[anchor=west, font=\footnotesize] at (3.62,{\yb+3.05*\u}) {count at checkpoint $h$};
  \draw[black, line width=0.9pt] (3.45,{\yb+2.2*\u}) -- (3.6,{\yb+2.2*\u});
  \node[anchor=west, font=\footnotesize] at (3.62,{\yb+2.2*\u}) {physical occupancy};
  \draw[decorate, decoration={brace, mirror, amplitude=4pt}] (0.02,{\yb-0.5}) -- (2.98,{\yb-0.5})
      node[midway, below=4pt, font=\footnotesize] {delivery days $t\in\mathcal{T}$};
  \draw[decorate, decoration={brace, mirror, amplitude=4pt}] (3.02,{\yb-0.5}) -- (5,{\yb-0.5})
      node[midway, below=4pt, font=\footnotesize] {tail checkpoints $T<h\le H$};
\end{tikzpicture}
\caption{Checkpoint timing for one locker with $T=3$, $D^{\max}=3$ and $H=T+D^{\max}-1=5$. Shaded bands are the daily delivery periods (08:00--16:00), and colours indicate the delivery day $\delta_i$. (a)~A parcel is counted at checkpoint $h$ if it occupies a compartment during the delivery period of day $h$, and its dwell time $D_i$ is the number of checkpoints at which it is counted. Parcel~3 is collected on day~3 before the vehicle arrives but is still counted at $h=3$; parcel~4 is collected on the morning of day~4 before the delivery period opens, so $D_4=1$. (b)~The count at checkpoint $h$ aggregates the counted parcels of all cohorts and bounds the physical occupancy until the next delivery period opens, so capacity only needs to be checked at the checkpoints.}
\label{fig:checkpoints}
\end{figure}

Time is measured in operating days. Operating day $h$ begins when the delivery period of day $h$ opens, i.e., when vehicles may first leave the depot, and ends when the next delivery period opens. Checkpoint $h$ is the capacity check of operating day $h$: a parcel is counted at checkpoint $h$ if it occupies a compartment at some time during the delivery period of day $h$, that is, if it is deposited during that period or has not yet been collected when the period opens, as shown in Figure~\ref{fig:checkpoints}(a). A parcel delivered to a locker on day $\delta_i$ is collected after a random dwell time $D_i\in\{1,\dots,D^{\max}\}$, defined as the number of checkpoints at which it is counted, namely $\delta_i,\dots,\delta_i+D_i-1$. Equivalently, $D_i-1$ is the number of delivery-period openings between delivery and collection, so a dwell time of one means that the customer collects the parcel before the next delivery period opens, either on the delivery day or overnight. Because $D_i$ is determined by the operating day of collection rather than by the time at which the vehicle arrives, its law can be specified independently of the routing decisions.

The occupancy of a locker at checkpoint $h$ aggregates the counted parcels of up to $D^{\max}$ consecutive delivery cohorts, as shown in Figure~\ref{fig:checkpoints}(b). Every parcel present in the locker during operating day $h$ was either deposited on day $h$ or was already there when the delivery period opened, so this count bounds the physical occupancy throughout operating day $h$; the bound is attained unless a parcel is collected between the opening of the delivery period and the arrival of the vehicle. Respecting the capacity at the checkpoints therefore guarantees it at all times, and the times of day of deliveries and collections are not needed. The checkpoint horizon satisfies $H\ge T+D^{\max}-1$, so that the last checkpoint at which any parcel can be counted, $\delta_i+D_i-1$, belongs to $\mathcal{H}$. No parcels are deposited after day $T$, so with a constant capacity the rows of the tail checkpoints $h>T$ are implied by that of checkpoint $T$; they are needed only when $C_{\ell h}$ varies over time, for example because of maintenance or reserved compartments.

We make the following assumptions.
\begin{enumerate}
 \item[(A1)] \emph{Unit demands.} Each parcel occupies one compartment and one unit of vehicle capacity, $q_i=1$.
 \item[(A2)] \emph{Empty initial inventory.} No parcel of the modelled population occupies a locker before day~$1$. This condition simplifies the initialisation and notation; nonempty initial inventories can be incorporated as discussed in Section~\ref{subsec:scope}.

 \item[(A3)] \emph{Common independent dwell law.} The dwell times $D_i$ are mutually independent and identically distributed with $p_d=\Pr(D_i=d)$ for $d=1,\ldots,D^{\max}$, where $p_d\ge0$ and $\sum_{d=1}^{D^{\max}}p_d=1$, independently of the customer, of the selected locker and of all decisions.
 \item[(A4)] \emph{Vehicles and locker visits.} Vehicles are homogeneous with capacity $Q\ge1$. Every route starts and ends at the depot, each locker receives at most one nonempty visit per day, and the visiting vehicle carries its entire daily deposit. The computational baseline assumes nonbinding vehicle availability and a fixed service duration per locker visit.
 \item[(A5)] \emph{Here-and-now decisions without recourse.} All customer assignments and daily vehicle routes are determined before the pickup times are observed and remain fixed throughout execution.
\end{enumerate}
Assumptions (A1)--(A3) drive the probabilistic analysis, whereas (A4) and (A5) fix the operational setting. Section~\ref{subsec:scope} discusses the scope of these assumptions. 

Note that A3 is consistent with how lockers are usually operated and modelled: a maximum storage period bounds the dwell times, operators estimate their distribution from recent pickup records of comparable parcels rather than per customer \citep{sethuraman2024capacity}, and recent parcel-locker models use a common or type-specific distribution \citep{sailer2026dynamic,mancini2026stochastic}. Dwell laws that differ by day, locker or customer type, as observed in practice \citep{sethuraman2024capacity,ma2024location}, can be handled exactly in Section~\ref{subsec:scope}. Treating the law as exogenous assumes that the routes and the choice among a customer's eligible lockers do not materially change pickup behaviour. Independence approximates a setting in which individual schedules dominate pickup behaviour; shared shocks such as bad weather may make the computed reliability optimistic. Such dependence can be represented through joint pickup scenarios in the SAA formulation in Appendix~\ref{app:saa}. 

Let the binary variable $y_{i\ell}$ equal one if customer $i$ is assigned to locker $\ell$. Given a tolerance $\varepsilon\in[0,1)$, the joint chance constraint requires
\begin{equation}
 \Pr\!\left(\sum_{i:(i,\ell)\in\mathcal E}
 y_{i\ell}\,\ind\{\delta_i\le h<\delta_i+D_i\}\le C_{\ell h},\quad
 \forall\ell\in\mathcal L,\ \forall h\in\mathcal H\right)\ge1-\varepsilon,
 \label{eq:cp-chance}
\end{equation}
where the probability refers to the dwell law in (A3). Specifically, $\ind\{\delta_i\le h<\delta_i+D_i\}$ equals one exactly when the parcel of customer $i$, deposited at checkpoint $\delta_i$ and held for a random dwell time of $D_i$ checkpoints, is still uncollected at checkpoint $h$ (it occupies a compartment at checkpoints $\delta_i,\dots,\delta_i+D_i-1$), so the inner sum is the random number of assigned parcels present in locker $\ell$ at checkpoint $h$, and \eqref{eq:cp-chance} requires that all lockers respect their capacities at all checkpoints simultaneously with probability at least $1-\varepsilon$, rather than bounding the overflow probability of each pair $(\ell,h)$ separately. The MP-VRPL-SPT consists in selecting assignments and daily routes that serve every customer exactly once, respect vehicle capacity and time windows on every day, and satisfy constraint~\eqref{eq:cp-chance}, at minimum total traversal and assignment cost. 

\subsection{Count representation of joint reliability}
\label{subsec:cp-count}

Define the daily deposit count of locker $\ell$ and its upper bound by
\begin{equation}
 n_{t\ell}=\sum_{i\in\mathcal I_{t\ell}}y_{i\ell},\qquad
 K_{t\ell}=\min\{\lfloor Q\rfloor,\,C_{\ell t},\,|\mathcal I_{t\ell}|\}.
 \label{eq:cp-count-bound}
\end{equation}
The three terms of the bound follow from the single-vehicle deposit rule in (A4), from the fact that every newly deposited parcel occupies a compartment at its delivery-day checkpoint, and from assignment eligibility. The bound restricts new deposits only; occupancy carried over from earlier days is accounted for in the reliability calculation. Let $\bn_\ell=(n_{1\ell},\ldots,n_{T\ell})$ denote the deposit trajectory of locker $\ell$. For a fixed trajectory $\bn$, the reliability of locker $\ell$ is
\begin{equation}
 P_\ell(\bn)=\Pr\!\left(
 \sum_{t=1}^{T}\sum_{j=1}^{n_t}\ind\{t\le h<t+D_{tj}\}
 \le C_{\ell h},\quad\forall h\in\mathcal H\right),
 \label{eq:cp-locker-reliability}
\end{equation}
where the $D_{tj}$ are independent copies of the common dwell time. Note that $D_{tj}$ is the dwell time of the $j$-th parcel deposited on day $t$, and all $D_{tj}$ are independent and identically distributed with the dwell law of (A3). The index $j$ only counts the $n_t$ parcels deposited on day $t$; it does not identify customers. Because dwell times are i.i.d., the $n_t$ customers assigned to the locker on day $t$ have the same joint dwell distribution whoever they are, so the reliability depends on the assignment only through the trajectory $\bn$. The event in constraint~\eqref{eq:cp-locker-reliability} covers all checkpoints, including those after day $T$.

\begin{proposition}[count sufficiency and joint reliability]\label{prop:count}
Under (A1)--(A3), for every assignment $y$ the reliability of locker $\ell$ at all checkpoints depends on $y$ only through its trajectory $\bn_\ell$, and the probability in constraint~\eqref{eq:cp-chance} equals $\prod_{\ell\in\mathcal L}P_\ell(\bn_\ell)$.
\end{proposition}
\begin{proof}
By (A1), each parcel assigned to locker $\ell$ occupies exactly one compartment, so the occupancy of the locker at checkpoint $h$ is the number of its parcels present at $h$, that is, delivered by $h$ and not yet collected, and by (A2) no other parcel contributes to it. By (A3), the dwell times of all parcels are independent and identically distributed, so the joint distribution of the occupancy trajectories of the parcels assigned to locker $\ell$ depends only on their number in each cohort, not on their identities. Hence the distribution of the total occupancy of the locker at all checkpoints depends on $y$ only through $\bn_\ell$; so does the reliability of the locker, which equals $P_\ell(\bn_\ell)$ in constraint~\eqref{eq:cp-locker-reliability}. Each parcel is assigned to at most one locker, so distinct lockers contain disjoint sets of parcels whose dwell times are independent by (A3), and their effective capacity calendars are deterministic by (A2). The all-checkpoint capacity events of distinct lockers are therefore independent, so the probability in constraint~\eqref{eq:cp-chance}, which is the probability that all of them hold, equals the product of the locker reliabilities.
\end{proof}

Proposition~\ref{prop:count} separates the identities of the assigned customers, which determine eligibility, assignment cost and home-service requirements, from the stochastic occupancy calculation, which depends only on counts. 

\subsection{Reliability evaluation and trajectory menus}
\label{subsec:cp-dp}

We evaluate $P_\ell(\bn)$ exactly by a dynamic program that adds the delivery cohorts one day at a time. Its state records, for the next $D^{\max}$ checkpoints only, how many compartments the parcels deposited so far will still occupy, and each cohort enters through the numbers of its parcels that share the same dwell time rather than through individual pickup times.

For a cohort of $n$ new parcels, let $m_d$ be the number of these parcels whose dwell time equals $d$, and let $\bmm=(m_1,\ldots,m_{D^{\max}})$. Because the $n$ dwell times are drawn independently from $(p_1,\ldots,p_{D^{\max}})$ by (A3), the split $\bmm$ occurs with the multinomial probability
\begin{equation}
 q(\bmm\mid n)=
 \frac{n!}{\prod_{d=1}^{D^{\max}}m_d!}
 \prod_{d=1}^{D^{\max}}p_d^{m_d},\qquad
 \bmm\in\mathbb Z_+^{D^{\max}},\quad
 \sum_{d=1}^{D^{\max}}m_d=n,
 \label{eq:cp-multinomial}
\end{equation}
where the first factor counts the ways of distributing the $n$ parcels over the dwell times, with the convention $0^0=1$; splits of zero probability are omitted.

Immediately before cohort $t$ is added, the state $\bs=(s_0,\ldots,s_{D^{\max}-1})$ records the occupancy that the earlier cohorts have already committed: $s_j$ is the number of compartments that parcels deposited before day $t$ still occupy at checkpoint $t+j$. Later checkpoints need not be stored, since no dwell time exceeds $D^{\max}$. Let $F_t(\bs)$ be the probability that the dwell times of cohorts $1,\ldots,t-1$ produce the state $\bs$ and that the occupancy generated by these cohorts respects the capacity at every checkpoint; by (A2), $F_1(\boldsymbol0)=1$ and $F_1$ is zero elsewhere. Every new parcel occupies a compartment on its delivery day, so the occupancy at checkpoint $t$ becomes $s_0+n_t$, and a state can be extended only if the current checkpoint is respected,
\begin{equation}
 s_0+n_t\le C_{\ell t}.
 \label{eq:cp-current-checkpoint}
\end{equation}
For each split $\bmm$ of cohort $t$, the successor state refers to the checkpoints $t+1,\ldots,t+D^{\max}$. The earlier cohorts contribute the shifted entries $s_{j+1}$, and a new parcel with dwell time $d$ occupies the checkpoints $t,\ldots,t+d-1$, so it is still present at checkpoint $t+1+j$ exactly when $d\ge j+2$. Hence
\begin{equation}
 s'_j=s_{j+1}+\sum_{d=j+2}^{D^{\max}}m_d,
 \qquad j=0,\ldots,D^{\max}-1,
 \label{eq:cp-risk-transition}
\end{equation}
where $s_{D^{\max}}=0$ and an empty sum equals zero. The transition is discarded if $s'_j>C_{\ell,t+1+j}$ for some represented checkpoint $t+1+j\le H$; otherwise, the mass $F_t(\bs)\,q(\bmm\mid n_t)$ is added to $F_{t+1}(\bs')$, merging all transitions that lead to the same state. Early rejection is valid because later deposits cannot reduce the occupancy already committed at a fixed future checkpoint, so a rejected path violates the capacity under every continuation. Every split is weighted by its multinomial probability, and the occupancy of every checkpoint, including those after day $T$, is tested whenever it changes, so the mass that survives after the last cohort is exactly the reliability,
\begin{equation}
 P_\ell(\bn)=\sum_{\bs}F_{T+1}(\bs).
 \label{eq:cp-dp-probability}
\end{equation}
Because one split fixes the contribution of a cohort to all later checkpoints at once, the calculation retains the dependence between successive checkpoints while aggregating the parcels of each cohort. The state space is bounded by $\prod_{j=0}^{D^{\max}-1}(\max_h C_{\ell h}+1)$, and no customer-specific pickup scenario is enumerated.

For each locker, we run the dynamic program for each of the at most $\prod_{t\in\mathcal T}(K_{t\ell}+1)$ trajectories that respect the daily bounds of constraint~\eqref{eq:cp-count-bound}, and form the menu of individually admissible trajectories together with their risk coefficients,
\begin{equation}
 \mathcal N_\ell=\bigl\{\bn\in\mathbb Z_+^T:
 n_t\le K_{t\ell}\ \forall t\in\mathcal T,\ P_\ell(\bn)\ge1-\varepsilon\bigr\},
 \qquad \rho_{\ell\bn}=-\log P_\ell(\bn),
 \label{eq:cp-menu}
\end{equation}
and set $R=-\log(1-\varepsilon)$. The coefficient $\rho_{\ell\bn}\ge0$ measures, on a logarithmic scale, the reliability given up by trajectory $\bn$, and $R$ is the total amount that the joint chance constraint tolerates. Discarding trajectories with $P_\ell(\bn)<1-\varepsilon$ is valid because a product of probabilities cannot exceed any of its factors, so such a trajectory cannot be part of any solution satisfying constraint~\eqref{eq:cp-chance}. All admissible trajectories are retained. Since every retained probability is positive, logarithms can be taken on both sides of the product inequality, and Proposition~\ref{prop:count} identifies the product with the probability in constraint~\eqref{eq:cp-chance}; the joint chance constraint is therefore exactly equivalent to a linear budget constraint,
\begin{equation}
 \prod_{\ell\in\mathcal L}P_\ell(\bn_\ell)\ge1-\varepsilon
 \quad\Longleftrightarrow\quad
 \sum_{\ell\in\mathcal L}\rho_{\ell\bn_\ell}\le R.
 \label{eq:cp-log-budget}
\end{equation}
The right-hand side is a single risk budget shared by all lockers, because the joint reliability is a product over lockers; separate locker budgets would not represent the same event. The probabilities and risk coefficients are computed once, before optimisation.

\subsection{Compact probability formulation}
\label{subsec:cp-milp}

Let $x_{tij}$ indicate the use of arc $(i,j)$ on day $t$, and let $w_{t\ell}$ indicate a non-empty visit to locker $\ell$ on day $t$. The continuous variable $\varphi_{tij}$ is the remaining vehicle load on arc $(i,j)$, and $\tau_{tv}$ is the service-start time at a non-depot node $v$. Define the level set $\mathcal K_{t\ell}=\{0,\ldots,K_{t\ell}\}$. The binary variable $\nu_{\ell\bn}$ selects a trajectory $\bn\in\mathcal N_\ell$, and $g_{t\ell k}$ indicates that locker $\ell$ receives deposit level $k\in\mathcal K_{t\ell}$ on day $t$. The continuous variable $\yhat_{i\ell}^{\,k}$ is the portion of assignment $y_{i\ell}$ associated with positive level $k$ on day $\delta_i$. The trajectory-selection constraints below imply the integrality of $g$, so a continuous declaration suffices.

The time constraints use the valid constants
\begin{align}
 M_{0j}^{\mathrm{time}}&=\max\{0,a_0+\sigma_0+\theta_{0j}-a_j\},
 &&(0,j)\in\mathcal A_t,\label{eq:cp-Mstart}\\
 M_{ij}^{\mathrm{time}}&=\max\{0,b_i+\sigma_i+\theta_{ij}-a_j\},
 &&(i,j)\in\mathcal A_t,\ i,j\ne0,\label{eq:cp-Minternal}\\
 M_{i0}^{\mathrm{time}}&=\max\{0,b_i+\sigma_i+\theta_{i0}-b_0\},
 &&(i,0)\in\mathcal A_t.\label{eq:cp-Mreturn}
\end{align}
The compact probability formulation is
\begin{subequations}\label{eq:cp-milp}
\begin{align}
 \min\quad &\sum_{t\in\mathcal T}\sum_{(i,j)\in\mathcal A_t}c_{ij}x_{tij}
 +\sum_{(i,\ell)\in\mathcal E}f_{i\ell}y_{i\ell}
 &&\label{eq:cp-obj}\\
 \text{s.t.}\quad
 &\sum_{j\in\Gamma_{\delta_i}^+(i)}x_{\delta_i ij}
 =1-\sum_{\ell\in\mathcal L_i}y_{i\ell}
 &&i\in\mathcal C,\label{eq:cp-home-out}\\
 &\sum_{j\in\Gamma_{\delta_i}^-(i)}x_{\delta_i ji}
 =1-\sum_{\ell\in\mathcal L_i}y_{i\ell}
 &&i\in\mathcal C,\label{eq:cp-home-in}\\
 &\sum_{j\in\Gamma_t^+(\ell)}x_{t\ell j}=w_{t\ell}
 &&t\in\mathcal T,\ \ell\in\mathcal L,\label{eq:cp-locker-out}\\
 &\sum_{j\in\Gamma_t^-(\ell)}x_{tj\ell}=w_{t\ell}
 &&t\in\mathcal T,\ \ell\in\mathcal L,\label{eq:cp-locker-in}\\
 &\sum_{i\in\mathcal I_{t\ell}}y_{i\ell}\le Qw_{t\ell}
 &&t\in\mathcal T,\ \ell\in\mathcal L,\label{eq:cp-locker-load}\\
 &w_{t\ell}\le\sum_{i\in\mathcal I_{t\ell}}y_{i\ell}
 &&t\in\mathcal T,\ \ell\in\mathcal L,\label{eq:cp-nonempty}\\
 &y_{i\ell}\le w_{\delta_i\ell}
 &&(i,\ell)\in\mathcal E,\label{eq:cp-activation}\\
 &\sum_{j\in\Gamma_t^+(0)}x_{t0j}
 =\sum_{i\in\Gamma_t^-(0)}x_{ti0}
 &&t\in\mathcal T,\label{eq:cp-depot-balance}\\
 &\sum_{j\in\Gamma_t^+(0)}x_{t0j}\le\overline K_t
 &&t\in\mathcal T,\label{eq:cp-fleet}\\
 &0\le\varphi_{tij}\le Qx_{tij}
 &&t\in\mathcal T,\ (i,j)\in\mathcal A_t,\label{eq:cp-flow-bound}\\
 &\varphi_{ti0}=0
 &&t\in\mathcal T,\ (i,0)\in\mathcal A_t,\label{eq:cp-empty-return}\\
 &\sum_{j\in\Gamma_t^-(i)}\varphi_{tji}
 -\sum_{j\in\Gamma_t^+(i)}\varphi_{tij}
 =1-\sum_{\ell\in\mathcal L_i}y_{i\ell}
 &&t\in\mathcal T,\ i\in\mathcal C_t,\label{eq:cp-home-flow}\\
 &\sum_{j\in\Gamma_t^-(\ell)}\varphi_{tj\ell}
 -\sum_{j\in\Gamma_t^+(\ell)}\varphi_{t\ell j}
 =\sum_{i\in\mathcal I_{t\ell}}y_{i\ell}
 &&t\in\mathcal T,\ \ell\in\mathcal L,\label{eq:cp-locker-flow}\\
 &a_v\le\tau_{tv}\le b_v
 &&t\in\mathcal T,\ v\in\mathcal V_t\setminus\{0\},\label{eq:cp-window}\\
 &\tau_{tj}\ge a_0+\sigma_0+\theta_{0j}
 -M_{0j}^{\mathrm{time}}(1-x_{t0j})
 &&t\in\mathcal T,\ (0,j)\in\mathcal A_t,\label{eq:cp-start-time}\\
 &\tau_{tj}\ge\tau_{ti}+\sigma_i+\theta_{ij}
 -M_{ij}^{\mathrm{time}}(1-x_{tij})
 &&\substack{t\in\mathcal T,\ (i,j)\in\mathcal A_t,\\i,j\ne0},\label{eq:cp-internal-time}\\
 &\tau_{ti}+\sigma_i+\theta_{i0}\le b_0
 +M_{i0}^{\mathrm{time}}(1-x_{ti0})
 &&t\in\mathcal T,\ (i,0)\in\mathcal A_t,\label{eq:cp-return-time}\\
 &x_{tij}+x_{tji}\le1
 &&\substack{t\in\mathcal T,\ i<j,\ i,j\ne0,\\(i,j),(j,i)\in\mathcal A_t},\label{eq:cp-two-cycle}\\
 &\sum_{\bn\in\mathcal N_\ell}\nu_{\ell\bn}=1
 &&\ell\in\mathcal L,\label{eq:cp-menu-select}\\
 &g_{t\ell k}=\sum_{\substack{\bn\in\mathcal N_\ell\\n_t=k}}
 \nu_{\ell\bn}
 &&t\in\mathcal T,\ \ell\in\mathcal L,\ k\in\mathcal K_{t\ell},\label{eq:cp-menu-level}\\
 &w_{t\ell}=\sum_{k=1}^{K_{t\ell}}g_{t\ell k}
 &&t\in\mathcal T,\ \ell\in\mathcal L,\label{eq:cp-visit-level}\\
 &y_{i\ell}=\sum_{k=1}^{K_{\delta_i\ell}}\yhat_{i\ell}^{\,k}
 &&(i,\ell)\in\mathcal E,\label{eq:cp-hull-sum}\\
 &\sum_{i\in\mathcal I_{t\ell}}\yhat_{i\ell}^{\,k}=k\,g_{t\ell k}
 &&t\in\mathcal T,\ \ell\in\mathcal L,\ 1\le k\le K_{t\ell},\label{eq:cp-hull-count}\\
 &0\le\yhat_{i\ell}^{\,k}\le g_{\delta_i\ell k}
 &&(i,\ell)\in\mathcal E,\ 1\le k\le K_{\delta_i\ell},\label{eq:cp-hull-bound}\\
 &\sum_{\ell\in\mathcal L}\sum_{\bn\in\mathcal N_\ell}
 \rho_{\ell\bn}\nu_{\ell\bn}\le R
 &&\label{eq:cp-risk}
\end{align}
\end{subequations}
\begin{equation}
 x_{tij},\ w_{t\ell},\ y_{i\ell},\ \nu_{\ell\bn}\in\{0,1\},
 \qquad g_{t\ell k}\ge0,\qquad \tau_{tv}\in\mathbb R.
 \label{eq:cp-domains}
\end{equation}
The domains in constraint~\eqref{eq:cp-domains} apply over the index sets specified above; bounds for $\varphi$ and $\yhat$ are given in Eqs.~\eqref{eq:cp-flow-bound} and~\eqref{eq:cp-hull-bound}, and all empty sums equal zero. In particular, $K_{t\ell}=0$ forces a zero deposit and no visit on day $t$.

Objective~\eqref{eq:cp-obj} minimises the traversal and assignment costs. Constraints~\eqref{eq:cp-home-out}--\eqref{eq:cp-locker-in} impose home service or locker assignment for every customer and at most one daily visit to each locker. Constraints~\eqref{eq:cp-locker-load}--\eqref{eq:cp-activation} link assignments to visits, and Constraints~\eqref{eq:cp-depot-balance}--\eqref{eq:cp-fleet} balance the depot and impose the route bound. Constraints~\eqref{eq:cp-flow-bound}--\eqref{eq:cp-locker-flow} enforce vehicle capacity through load flows; summing flow conservation around a cycle disconnected from the depot would give zero net inflow but a strictly positive delivery, so such cycles are excluded. Constraints~\eqref{eq:cp-window}--\eqref{eq:cp-return-time} impose the service windows and a timely return to the depot, and Constraints~\eqref{eq:cp-two-cycle} are valid two-cycle inequalities. Constraints~\eqref{eq:cp-menu-select}--\eqref{eq:cp-visit-level} select one complete trajectory per locker, expose its daily levels, including the zero level, and tie a positive level to a visit. Constraints~\eqref{eq:cp-hull-sum}--\eqref{eq:cp-hull-bound} identify the customers that compose each deposit, and Constraint~\eqref{eq:cp-risk} enforces the joint reliability requirement through constraint~\eqref{eq:cp-log-budget}.

\subsection{Assignment-level strengthening and exactness}
\label{subsec:cp-hull}

The assignment-level constraints~\eqref{eq:cp-hull-sum}--\eqref{eq:cp-hull-bound} imply
\begin{equation}
 \sum_{i\in\mathcal I_{t\ell}}y_{i\ell}
 =\sum_{k=1}^{K_{t\ell}}k\,g_{t\ell k}
 =\sum_{\bn\in\mathcal N_\ell}n_t\nu_{\ell\bn},
 \label{eq:cp-implied-count}
\end{equation}
so the selected trajectory is exactly the sequence of assigned daily counts. The aggregate equality~\eqref{eq:cp-implied-count} would be sufficient for integer solutions, but its linear relaxation only matches average counts with average levels. The disaggregated form preserves the compatibility of the assignments with each deposit level, as the following result shows.

\begin{proposition}[local assignment-level hull]\label{prop:hull}
For a fixed pair $(t,\ell)$, Constraints~\eqref{eq:cp-hull-sum}--\eqref{eq:cp-hull-bound}, together with $\sum_{k\in\mathcal K_{t\ell}}g_{t\ell k}=1$ and $g\ge0$, describe the convex hull of the vectors $(y,g)$ in which $g$ selects a single level $k\in\mathcal K_{t\ell}$ and $y\in\{0,1\}^{\mathcal I_{t\ell}}$ assigns exactly $k$ customers.
\end{proposition}
\begin{proof}
At a fixed positive level $k$, the polytope $\{y\in[0,1]^{\mathcal I_{t\ell}}:\sum_{i}y_i=k\}$ has integral vertices. Scaling this polytope by the weight $g_{t\ell k}$ gives $\sum_i\yhat_{i\ell}^{\,k}=k\,g_{t\ell k}$ and $0\le\yhat_{i\ell}^{\,k}\le g_{t\ell k}$, which are Constraints~\eqref{eq:cp-hull-count} and~\eqref{eq:cp-hull-bound}; the zero-level polytope consists of the zero assignment only. Summing the scaled copies over the level simplex $\sum_k g_{t\ell k}=1$ and setting $y_{i\ell}=\sum_k\yhat_{i\ell}^{\,k}$, which is Constraint~\eqref{eq:cp-hull-sum}, yields precisely the convex hull of the union of the level-specific integer sets.
\end{proof}

Proposition~\ref{prop:hull} is a local result: the complete formulation can remain fractional in its routing, trajectory and cross-locker risk decisions, and an integer value of $\sum_k k\,g_{t\ell k}$ does not imply that a single level or trajectory has been selected. The level links and the integrality of $\nu$ are therefore retained. Together with constraint~\eqref{eq:cp-visit-level}, the hull constraints imply $w_{t\ell}\le\sum_i y_{i\ell}\le K_{t\ell}w_{t\ell}\le Qw_{t\ell}$ and $y_{i\ell}\le w_{\delta_i\ell}$, so Constraints~\eqref{eq:cp-locker-load}--\eqref{eq:cp-activation} are redundant in formulation~\eqref{eq:cp-milp}--\eqref{eq:cp-domains}; they are stated explicitly because they carry the operational links in the sample-based formulation of Appendix~\ref{app:saa}.

\begin{proposition}[exact compact formulation]\label{prop:compact}
Under (A1)--(A5), formulation~\eqref{eq:cp-milp}--\eqref{eq:cp-domains} has the same optimal value as the routing and assignment problem subject to the joint chance constraint~\eqref{eq:cp-chance}.
\end{proposition}

\begin{proof}
For any feasible operational plan, set its arc, visit and assignment variables, use the actual residual vehicle loads and service-start times, and select the daily count trajectory $\boldsymbol{n}_\ell$ of each locker. By Proposition~\ref{prop:count}, the joint reliability of the plan equals $\prod_{\ell\in\mathcal{L}}P_\ell(\boldsymbol{n}_\ell)$, which is at least $1-\varepsilon$, so each factor is at least $1-\varepsilon$. Moreover, $n_{t\ell}\le K_{t\ell}$, since a deposit is carried by one vehicle, contains only eligible customers and cannot exceed $C_{\ell t}$ without certain overflow. Hence every selected trajectory belongs to its menu, and by constraint~\eqref{eq:cp-log-budget} the selected trajectories satisfy Constraint~\eqref{eq:cp-risk}. Setting the corresponding level variables to one and placing each locker assignment in the copy of its selected level satisfies the remaining constraints. A locker without parcels on a day takes level zero and is not visited, and an unused locker selects the zero trajectory, which is admissible with $\rho_{\ell\boldsymbol{0}}=0$ by (A2).

Conversely, in an integer solution of~\eqref{eq:cp-milp}--\eqref{eq:cp-domains}, each locker takes exactly one level $k$ per day, whose copy holds exactly $k$ assignments, and it is visited if and only if $k\ge1$, by a vehicle that unloads all $k$ parcels. Since every visited node thus receives at least one parcel, the degree and flow constraints exclude subtours and define elementary depot-to-depot routes within the vehicle capacity, the time constraints ensure time-window feasibility, and each locker deposit is carried by its unique visiting route. Equation~\eqref{eq:cp-implied-count} matches the selected trajectory to the assigned counts, so each count trajectory lies in its menu, and Constraint~\eqref{eq:cp-risk} implies the joint chance constraint by constraint~\eqref{eq:cp-log-budget} and Proposition~\ref{prop:count}. Both mappings preserve the objective value, so the two problems have the same optimal value.
\end{proof}

The formulation is compact in its routing representation, whereas the number of admissible trajectories can grow exponentially with the number of delivery days. Section~\ref{sec:mp-method} replaces the arc variables by route columns while retaining the trajectory menus and the assignment-level hull.

\subsection{Scope of the assumptions}
\label{subsec:scope}

The count representation relies on the exchangeability of parcels within a cohort, ensured by (A1) and (A3), while separability across lockers relies on the independence in (A3) and the deterministic effective capacity calendar. The empty initial inventory in (A2) simplifies initialisation but is not essential. The common dwell law in (A3) provides a pooled baseline for comparable pickup conditions, rather than asserting that pickup behaviour is universally identical. These assumptions can be relaxed at different costs.

Several extensions preserve the structure of the method. Day- or locker-specific dwell laws can be accommodated by evaluating each menu with the corresponding probabilities, provided independence is retained. Known calendar effects, such as weekends and public holidays, can be represented in this way. An initial inventory with a known collection schedule can be incorporated into the unavailable compartments $r_{\ell h}$. If the remaining pickup times are uncertain, the dynamic program can instead be initialised with the distribution of the inventory’s committed future occupancy, provided its occupancy processes are independent across lockers and independent of the new parcels. This requires residual pickup-time distributions, rather than only initial parcel counts, and may increase computational effort.

Heterogeneity can be captured by enlarging the menus. If customers fall into finitely many types with type-specific dwell laws or parcel sizes, parcels remain exchangeable within each type. The argument of Proposition~\ref{prop:count} then extends to trajectories recording the deposits of each type on each day, with corresponding capacity requirements and links to assignments and vehicle loads. The dynamic program and menus grow with the number of types. Fully customer-specific laws can be represented by assigning one type to each customer, but this largely removes the aggregation benefit.

Statistical dependence across lockers, for instance through shared weather or demand shocks, generally breaks the product structure in Proposition~\ref{prop:count}. If locker occupancy processes are conditionally independent given a common factor, the count representation may still hold, but joint reliability becomes a mixture of products, and the logarithmic budget~\eqref{eq:cp-log-budget} is generally no longer exact. Such settings require a different joint-reliability representation. Appendix~\ref{app:saa} provides an SAA alternative that accommodates dependence and heterogeneity at the cost of solving a sampled approximation with an off-the-shelf MILP solver. Continuous dwell times are not inherently excluded: under the same deposit-timing convention, their induced checkpoint-occupancy probabilities can be used when these are independent of route-determined deposit times.

On the routing side, nonbinding fleet availability and fixed locker service durations in (A4) simplify the routing component. A finite fleet requires daily route-count limits and corresponding dual contributions in pricing and bound calculations. Quantity-dependent service durations, such as a setup time plus a per-parcel handling time, require revised time resources and pricing. Representative route orderings must then be determined for each combination of stop set and deposit vector. These extensions preserve the reliability representation under the same day-based occupancy convention.

A5 defines advance planning without recourse. Allowing assignments or routes to respond to observed pickups requires a multistage decision model. Rolling-horizon replanning offers an operational alternative based on observed occupancy and updated residual pickup-time distributions, but does not establish multistage optimality or automatically preserve the original horizon-wide reliability guarantee.

\section{Exact solution approach}
\label{sec:mp-method}

The compact formulation describes each vehicle tour through arc, load-flow and service-time variables, and the daily routing decisions interact across the horizon only through the locker deposit trajectories. We exploit this structure by representing each feasible daily tour, together with its complete locker deposits, as a column, while the customer assignments and reliability choices remain in a coordinating master problem. This section derives the route-based master problem and its pricing problem, and shows how column generation and reduced-cost completion yield a certified integer optimum.

\subsection{Daily route-and-deposit columns}
\label{subsec:mp-columns}

Following the separation of routing and assignment decisions in \citet{oliveira2026lockers}, we keep the eligible assignment variables $y_{i\ell}$ explicit. A column specifies the home customers visited by one vehicle, the lockers it visits and the number of parcels deposited at each visited locker; the identities of the locker customers are selected in the master problem. Under (A1) and (A3), these identities affect eligibility and assignment cost but neither the route resources nor the reliability once the counts are fixed.

Let $\mathcal R_t$ contain all feasible route-and-deposit columns for day $t$. For $r\in\mathcal R_t$, denote its home-customer set by $\mathcal C_r$, its visited-locker set by $\mathcal L_r$ and its positive integer deposit at locker $\ell\in\mathcal L_r$ by $k_{\ell r}$. Every column satisfies
\begin{equation}
 |\mathcal C_r|+\sum_{\ell\in\mathcal L_r}k_{\ell r}\le Q,
 \qquad 1\le k_{\ell r}\le K_{t\ell}\quad(\ell\in\mathcal L_r).
 \label{eq:mp-column-capacity}
\end{equation}
Its physical route is non-empty, starts and ends at the depot, uses only arcs in $\mathcal A_t$, visits each selected stop once, and respects the node time windows and the depot horizon. For an ordering $(0,v_1,\ldots,v_m,0)$ of the stops, the earliest service starts are
\begin{equation}
 e_{v_1}=\max\{a_{v_1},a_0+\sigma_0+\theta_{0v_1}\},\qquad
 e_{v_{j+1}}=\max\{a_{v_{j+1}},e_{v_j}+\sigma_{v_j}+\theta_{v_jv_{j+1}}\},
 \label{eq:mp-route-time}
\end{equation}
and feasibility requires $e_{v_j}\le b_{v_j}$ at every stop and $e_{v_m}+\sigma_{v_m}+\theta_{v_m0}\le b_0$. Waiting is permitted, and travel times $\theta_{ij}$ remain distinct from costs $c_{ij}$.

For a fixed set of physical stops, only a cheapest time-feasible ordering is needed: service durations and windows depend only on the stops, so the same ordering can represent every feasible deposit vector on that set, and replacing an ordering by a cheaper feasible one preserves all home visits and locker deposits. Let $c_r$ denote the traversal cost of this ordering. Besides $c_r$, a column enters the master problem only through two families of 0--1 coefficients that record what it delivers:
\begin{equation}
 a_{ir}=\ind\{i\in\mathcal C_r\},\qquad
 b_{\ell kr}=\ind\{\ell\in\mathcal L_r,\ k_{\ell r}=k\}.
 \label{eq:mp-column-coefficients}
\end{equation}
Here $a_{ir}=1$ exactly when column $r$ serves customer $i$ at home. Likewise, $b_{\ell kr}=1$ exactly when column $r$ visits locker $\ell$ and deposits $k$ parcels there: for each visited locker exactly one level $k$ has $b_{\ell kr}=1$, and all coefficients of an unvisited locker are zero. The level index is needed because the master problem matches the deposit of a selected column to the level variable $g_{t\ell k}$ of Section~\ref{sec:cp-model}, and through it to the selected trajectory of the locker. Columns with the same home set $\mathcal C_r$ and deposit vector $(k_{\ell r})_{\ell\in\mathcal L_r}$ therefore have identical master coefficients and differ only in $c_r$, so retaining a cheapest feasible representative preserves the optimum. This reduction leaves the alternative customer-to-locker assignments untouched, since they remain explicit in $y$.

\subsection{Route-based master problem}
\label{subsec:mp-master}

Let the binary variable $\lambda_r$ select column $r$. Retaining the assignment variables $y$, the trajectory variables $\nu$, the level variables $g$ and the disaggregated assignments $\yhat$ of Section~\ref{sec:cp-model}, the route-based master problem is
\begin{subequations}\label{eq:mp-master}
\begin{align}
 \min\quad &\sum_{t\in\mathcal T}\sum_{r\in\mathcal R_t}c_r\lambda_r
       +\sum_{(i,\ell)\in\mathcal E}f_{i\ell}y_{i\ell}
       &&\label{eq:mp-master-obj}\\
 \text{s.t.}\quad
 &\sum_{r\in\mathcal R_{\delta_i}}a_{ir}\lambda_r+
       \sum_{\ell\in\mathcal L_i}y_{i\ell}=1
       && i\in\mathcal C,\label{eq:mp-coverage}\\
 &\sum_{r\in\mathcal R_t}b_{\ell kr}\lambda_r=g_{t\ell k}
       && t\in\mathcal T,\ \ell\in\mathcal L,\ 1\le k\le K_{t\ell},
       \label{eq:mp-route-level}\\
 &\sum_{\bn\in\mathcal N_\ell}\nu_{\ell\bn}=1
       &&\ell\in\mathcal L,\label{eq:mp-one-trajectory}\\
 &\sum_{\substack{\bn\in\mathcal N_\ell\\n_t=k}}
       \nu_{\ell\bn}=g_{t\ell k}
       &&t\in\mathcal T,\ \ell\in\mathcal L,\ k\in\mathcal K_{t\ell},
       \label{eq:mp-trajectory-level}\\
 &\sum_{\ell\in\mathcal L}\sum_{\bn\in\mathcal N_\ell}
       \rho_{\ell\bn}\nu_{\ell\bn}\le R,
       &&\label{eq:mp-risk-row}\\
 &y_{i\ell}=\sum_{k=1}^{K_{\delta_i\ell}}\yhat_{i\ell}^{\,k}
       &&(i,\ell)\in\mathcal E,\label{eq:mp-hull-sum}\\
 &\sum_{i\in\mathcal I_{t\ell}}\yhat_{i\ell}^{\,k}=k\,g_{t\ell k}
       &&t\in\mathcal T,\ \ell\in\mathcal L,\ 1\le k\le K_{t\ell},
       \label{eq:mp-hull-count}\\
 &0\le\yhat_{i\ell}^{\,k}\le g_{\delta_i\ell k}
       &&(i,\ell)\in\mathcal E,\ 1\le k\le K_{\delta_i\ell},
       \label{eq:mp-hull-bound}\\
 &\lambda_r\in\{0,1\},\quad y_{i\ell}\in\{0,1\},\quad
       \nu_{\ell\bn}\in\{0,1\},\quad g_{t\ell k}\ge0.
       &&\label{eq:mp-domains}
\end{align}
\end{subequations}
All domains in constraint~\eqref{eq:mp-domains} apply over their index sets, and empty sums equal zero; a locker with $K_{t\ell}=0$ receives neither assignments nor a positive-level column on day $t$.

Objective~\eqref{eq:mp-master-obj} preserves the traversal and assignment costs. Constraints~\eqref{eq:mp-coverage} select exactly one delivery mode for each customer. Constraints~\eqref{eq:mp-one-trajectory}--\eqref{eq:mp-trajectory-level} select one trajectory for each locker and expose its daily levels, including zero; together with Constraints~\eqref{eq:mp-route-level}, they ensure that a positive deposit is carried by exactly one column and that a zero deposit generates no visit, so a daily locker load cannot be split between vehicles. Constraints~\eqref{eq:mp-hull-sum}--\eqref{eq:mp-hull-bound} identify the customers that compose each deposit, and Constraint~\eqref{eq:mp-risk-row} coordinates the reliability of all lockers; the local hull argument of Proposition~\ref{prop:hull} applies without modification. No fleet row is needed in the unlimited-fleet setting: every selected column serves at least one distinct customer, directly or through a locker deposit, so at most $|\mathcal C_t|$ columns are selected on day $t$.

\begin{proposition}[route reformulation]\label{prop:route}
With complete column sets $\mathcal R_t$, $t\in\mathcal T$, formulation~\eqref{eq:mp-master} has the same optimal value as the compact formulation~\eqref{eq:cp-milp}--\eqref{eq:cp-domains}.
\end{proposition}
\begin{proof}
Consider a feasible solution of the compact formulation. Each vehicle defines a home set, a visited-locker set and the complete deposit at every visited locker; these choices satisfy constraint~\eqref{eq:mp-column-capacity} and admit a time-feasible ordering. Replacing that ordering by a cheapest feasible representative cannot increase the cost or change the deposit trajectories. Setting the corresponding $\lambda$, retaining $y$, selecting the induced trajectories and levels, and placing each assignment in its selected level copy satisfies all master constraints, including Constraint~\eqref{eq:mp-risk-row} by Proposition~\ref{prop:count}. Conversely, an integer master solution serves each customer at home or assigns it to one eligible locker. For each positive level, Constraint~\eqref{eq:mp-route-level} selects exactly one column carrying the entire deposit, and Constraints~\eqref{eq:mp-hull-sum}--\eqref{eq:mp-hull-count} supply its customer identities. Each selected column satisfies capacity and time windows, and the selected trajectories satisfy constraint~\eqref{eq:cp-chance} by constraint~\eqref{eq:cp-log-budget}. Reconstructing the routes preserves the master cost, which establishes equality of the optimal values.
\end{proof}

\subsection{Column generation and pricing}
\label{subsec:mp-cg}

The number of feasible route-and-deposit columns is large even for small daily cohorts. We therefore solve the linear relaxation of formulation~\eqref{eq:mp-master} over restricted sets $\mathcal R'_t\subseteq\mathcal R_t$ and generate further columns as needed. The assignment, trajectory and disaggregated linking variables remain explicit in this restricted master problem (RMP). Every customer admits a singleton home route in the tested instances; these routes and the zero-deposit trajectories initialise a feasible RMP and a first incumbent. For the dual derivation, we use the equivalent relaxation with $\lambda_r\ge0$ and omit the redundant upper bounds: every non-empty column contains either a home customer or a positive locker level, whose linking constraints already imply $\lambda_r\le1$.

Let $\alpha_i$ denote the dual multiplier of Constraint~\eqref{eq:mp-coverage} and $\beta_{t\ell k}$ that of Constraint~\eqref{eq:mp-route-level}, written with $g_{t\ell k}$ on the left-hand side with coefficient $-1$. The reduced cost of a day-$t$ column is
\begin{equation}
 \cbar_r=c_r-\sum_{i\in\mathcal C_t}\alpha_i a_{ir}
 -\sum_{\ell\in\mathcal L}\sum_{k=1}^{K_{t\ell}}\beta_{t\ell k}b_{\ell kr},
 \qquad r\in\mathcal R_t.
 \label{eq:mp-reduced-cost}
\end{equation}
The assignment cost $f_{i\ell}$ is charged through $y_{i\ell}$ and does not enter a column, and the risk row has zero column coefficients: the effect of the reliability requirement on pricing is transmitted entirely through the multipliers $\beta_{t\ell k}$ of the level links.

For each day, the pricing problem is
\begin{equation}
 \Delta_t=\min_{r\in\mathcal R_t}\cbar_r.
 \label{eq:mp-pricing}
\end{equation}
Equivalently, it chooses a set of physical stops $\mathcal S\subseteq\mathcal C_t\cup\mathcal L$, a time-feasible depot tour through $\mathcal S$ and a positive deposit level $k_\ell$ at each visited locker satisfying constraint~\eqref{eq:mp-column-capacity}, so as to minimise
\begin{equation}
 c_t(\mathcal S)-\sum_{i\in\mathcal S\cap\mathcal C_t}\alpha_i
 -\sum_{\ell\in\mathcal S\cap\mathcal L}\beta_{t\ell k_\ell},
 \label{eq:mp-pricing-expanded}
\end{equation}
where $c_t(\mathcal S)$ is the cost of a cheapest feasible tour through $\mathcal S$. This is an elementary shortest-path problem with load and service-time resources \citep{feillet2004exact}: a home visit consumes one unit of load, and a locker visit consumes its selected level and incurs the locker's service duration once. Pickup uncertainty enters only through the multipliers, so the pricing problem has the same structure as that of a deterministic vehicle routing problem with time windows and requires no scenario- or state-dependent resource.

We solve the pricing problem by a labelling algorithm that extends partial routes from the depot. Each label records its visited stops, the deposit level at each visited locker, its last stop, its service start there and its traversal cost. Two labels are compared only if their visited stops, deposit levels and last stop coincide; they then collect the same multipliers, and the label with no later service start and no larger traversal cost dominates, since every feasible continuation of the other remains feasible for it, with waiting if necessary. A later but cheaper label is not dominated and is retained. Labels with different visited stops or deposit levels are never compared, because their continuations generate different columns. The usual dominance for elementary shortest paths, which also compares labels with nested visited sets, would suffice to find the most negative reduced cost, but it is invalid for the reduced-cost completion, which must generate every column below its threshold. The retained labels therefore yield a cheapest feasible ordering for each stop set and deposit vector, which is the representative of Section~\ref{subsec:mp-columns}. Elementarity and the depot return condition are enforced in the route set of constraint~\eqref{eq:mp-pricing}.

Whenever pricing finds a column of negative reduced cost, it is added to the RMP, which is reoptimised. In exact arithmetic, an optimal RMP solution is optimal for the full linear relaxation once pricing establishes $\Delta_t\ge0$ for every day at the same dual solution. Two cautions apply. Before this condition is established, the RMP objective is not a valid lower bound on the integer problem, since a restricted column set can only increase the relaxation value. Moreover, a feasible pricing route only bounds $\Delta_t$ from above; a heuristic pricing run that fails to find an improving route proves nothing without a complete search or a valid lower bound on the pricing minimum.

\subsection{Valid dual bound and reduced-cost completion}
\label{subsec:mp-completion}

Solving the integer master problem over the columns generated for the linear relaxation yields a feasible incumbent but does not, in general, prove global optimality: a column with positive reduced cost may be required by an optimal integer solution. To close this gap, we apply the reduced-cost route enumeration strategy of \cite{baldacci2008exact} to the present master formulation, retaining all feasible columns whose reduced costs do not exceed the gap between a feasible upper bound and a valid dual lower bound.

Let $U$ be the cost of an incumbent that satisfies the product reliability requirement, and consider a valid dual bound for the full linear relaxation. Collect the explicit non-route variables $v=(y,\nu,g,\yhat)$ with finite bounds $\underline v_j\le v_j\le\overline v_j$, $j\in\mathcal J$; at the root node the bounds $0\le v_j\le1$ suffice. Write the master rows as $\sum_r A_{mr}\lambda_r+\sum_j B_{mj}v_j\ (=,\le,\ge)\ h_m$ with multipliers $\psi_m$ that respect the dual signs of a minimisation problem: $\psi_m\le0$ for a $\le$ row, $\psi_m\ge0$ for a $\ge$ row and free for an equality. With $d_j$ the objective coefficient of $v_j$, define
\begin{equation}
 \cbar_r=c_r-\sum_m A_{mr}\psi_m,\qquad
 s_j=d_j-\sum_m B_{mj}\psi_m,
 \label{eq:mp-dual-residuals}
\end{equation}
and
\begin{equation}
 L=\sum_m h_m\psi_m+
 \sum_{j\in\mathcal J}\min\{\underline v_j s_j,\overline v_j s_j\}.
 \label{eq:mp-dual-bound}
\end{equation}
Multiplying every row by its multiplier, summing, and bounding each term $s_jv_j$ by the worse endpoint of its box gives, for every feasible solution of the full formulation,
\begin{equation}
 \sum_r c_r\lambda_r+\sum_j d_jv_j
 \ge L+\sum_r\cbar_r\lambda_r.
 \label{eq:mp-completion-proof}
\end{equation}
Hence $L$ is a lower bound on the full integer problem whenever $\cbar_r\ge0$ for every column $r\in\mathcal R_t$, $t\in\mathcal T$, a condition that pricing verifies over the complete route sets. The residual term of the bounded explicit variables cannot in general be replaced by zero, because these variables are not priced. Any sign-compatible $\psi$ that passes the pricing check yields a valid $L$, even if $\psi$ is not an optimal dual solution; such a bound certifies optimality of the linear relaxation only if it also equals the RMP objective.

\begin{proposition}[safe column completion]\label{prop:completion}
Let $L$ be given by constraint~\eqref{eq:mp-dual-bound} with $\cbar_r\ge0$ for all columns. Every integer solution that uses column $r$ has cost at least $L+\cbar_r$. Consequently, every column with $\cbar_r>U-L$ can be excluded without eliminating an optimal solution of cost at most $U$.
\end{proposition}
\begin{proof}
All terms in the sum on the right-hand side of constraint~\eqref{eq:mp-completion-proof} are non-negative. If column $r$ is used, then $\lambda_r=1$, so the cost is at least $L+\cbar_r$. If this quantity exceeds $U$, the solution can neither improve nor tie the incumbent.
\end{proof}

Using the same certified multipliers throughout, we generate every column satisfying
\begin{equation}
 \cbar_r\le U-L,
 \label{eq:mp-completion-cutoff}
\end{equation}
retain the columns of the incumbent and solve the integer master problem over this completed pool. Equality is included in constraint~\eqref{eq:mp-completion-cutoff}, and columns whose exclusion is numerically uncertain are retained. By Proposition~\ref{prop:completion}, the completed pool contains an optimal solution, so an optimal solution of its integer master problem solves the full route formulation. The completion search uses the labelling algorithm of Section~\ref{subsec:mp-cg} with the threshold~\eqref{eq:mp-completion-cutoff} as acceptance criterion; the dominance rule remains valid because it discards only more expensive orderings of the same stop set and deposit vector. For a fixed dual bound, a tighter incumbent lowers the threshold and can substantially reduce the number of columns that must be generated.

\subsection{Full method}
\label{subsec:full_algo}

Algorithm~\ref{alg:exact-route} summarises the method. If the certified lower bound already equals the incumbent cost, optimality follows directly; otherwise, certification requires the generation of every column that meets the cutoff and an integer proof over the resulting pool. If pricing, completion or the final integer solve is interrupted, only the previously established bounds and feasible incumbents remain valid; an incomplete pool by itself provides no global certificate.

\begin{algorithm}[H]
\caption{Exact column generation and route completion}
\label{alg:exact-route}
\small
\SetAlgoLined
\KwIn{Routing data, effective capacities, dwell law $p$ and risk tolerance $\varepsilon$.}
\KwOut{An optimal delivery plan and its optimality certificate, if all steps finish.}
Compute the reliability menus $\mathcal N_\ell$, $\ell\in\mathcal L$, and their risk coefficients $\rho_{\ell\bn}$\;
Initialise a feasible RMP with singleton home routes and zero-deposit trajectories; record a verified incumbent of cost $U$\;
\Repeat{$\Delta_t\ge0$ for all $t\in\mathcal T$ at the same dual solution}{
 Solve the RMP; solve the pricing problem~\eqref{eq:mp-pricing} for every day and add the columns of negative reduced cost\;
}
Take sign-compatible multipliers $\psi$; verify $\cbar_r\ge0$ over $\mathcal R_t$ for all $t\in\mathcal T$ and compute $L$ from Eq.~\eqref{eq:mp-dual-bound}\;
Solve the integer RMP to improve $U$, accepting only verified product-reliability-feasible incumbents\;
\If{$L=U$}{\Return{the incumbent and its certificate}\;}
With the same $\psi$, generate every column with $\cbar_r\le U-L$ and add the incumbent columns\;
Solve the integer master problem over the completed pool with the same risk verification\;
\Return{the optimal plan, certified by the integer proof and Proposition~\ref{prop:completion}}\;
\end{algorithm}
\medskip

It is worthy mentioning that the logarithmic risk representation~\eqref{eq:cp-log-budget} is exact, but the coefficients $\rho_{\ell\bn}$ and $R$ are in general irrational and must be represented in floating-point arithmetic. For bounding purposes, both the compact and the route formulations round the risk coefficients downwards and the risk limit upwards, ensuring that no originally feasible solution is excluded by rounding. Since this representation contains every product-feasible solution, all lower bounds derived from it, including $L$ in Eq.~\eqref{eq:mp-dual-bound}, remain valid for the probability model. The same bounding rows and the same certified multipliers are used throughout column completion.

In lines~7 and~12 of Algorithm~\ref{alg:exact-route}, we verify the selected trajectory combination against the original product reliability condition after each integer master solve. This check guards against discrepancies caused by the floating-point representation of logarithmic risk coefficients and the solver’s feasibility tolerances. Only verified risk-feasible solutions may update the incumbent cost $U$. If a candidate fails verification, its trajectory selection is excluded and the integer master is re-solved over the same column pool, repeating the verification as necessary. The final solve over the completed pool follows the same procedure and must also establish optimality of the verified solution.

\section{Computational study}
\label{sec:experiments}

This section presents computational experiments to evaluate the proposed probability model and exact solution approach. Section~\ref{subsec:experimental-setup} describes the instances and experiment setup. Section~\ref{subsec:compact-comparison} compares the optimality certification and computational effort of the route-based method, the compact formulation and complete route enumeration. Section~\ref{subsec:completion-experiment} examines the contributions of reduced-cost completion and assignment-level strengthening. Section~\ref{subsec:exp-reliability-value} evaluates the cost and reliability of plans obtained using alternative capacity models, including SAA. Section~\ref{subsec:exp-sensitivity} investigates sensitivity to risk tolerance, locker capacity and pickup behaviour. Finally, Section~\ref{subsec:exp-limits} examines computational performance on instances with more lockers. 

\subsection{Instances, methods and experimental protocol}
\label{subsec:experimental-setup}

The instances are adapted from the VRPLTW benchmark of \citet{oliveira2026lockers}. We retain the original coordinates and time windows. Euclidean distances are used for both traversal costs $c_{ij}$ and travel times $\theta_{ij}$. A customer can use a locker within the instance radius of 20 distance units, and $f_{i\ell}$ equals one half of the rounded customer--locker distance. Customer and locker service durations are zero. Each customer requests one parcel, the unlimited homogeneous fleet has capacity $Q=7$, and a locker receives at most one nonempty visit per day.

The multi-period and stochastic attributes are synthetic extensions of these routing instances. Customers are allocated cyclically, in their original input order, to $T=3$ prescribed delivery days. The daily cohort sizes are $(14,13,13)$ for 40 customers and $(20,20,20)$ for 60 customers. In the base setting, $D^{\max}=3$, $(p_1,p_2,p_3)=(0.6,0.3,0.1)$ and $\varepsilon=0.05$. The operational checkpoint horizon is $H=T+D^{\max}-1=5$. There is no initial occupancy from the modelled parcels. Each locker has $\overline C_\ell=5$ physical compartments. These parameters are fixed before optimisation; carry-over from the modelled parcels is evaluated separately.

The main panel contains 40 instances: $|\mathcal C|\in\{40,60\}$, $|\mathcal L|\in\{4,6\}$, time-window parameter $w\in\{20,100\}$, and five instances per combination. An identifier such as \texttt{n40w20l4\_1} records these three parameters and the instance index. All 40 instances are used for the method comparison and hull ablation. The ten 40-customer, four-locker instances are used for the modelling comparison. Sensitivity experiments use indices 1--3 of each window class within that ten-instance panel. A separate limits panel contains twelve 60-customer instances with eight or ten lockers, both window classes, and indices 1--3.

We compare three exact methods. \emph{Compact} solves the compact probability formulation~\eqref{eq:cp-milp}--\eqref{eq:cp-domains} directly with Gurobi. \emph{Enum} enumerates the complete set of relevant daily route-and-deposit columns and solves the integer route master of Section~\ref{subsec:mp-master}. \emph{CG} applies the method of Section~\ref{sec:mp-method}: root column generation, a certified full-model dual bound, reduced-cost column completion and integer optimisation over the completed pool. All three retain the same reliability menus, assignment-level hull and product-reliability requirement. They use the validated outer risk representation for bounding and exact rational checks to accept integer plans. Hence the comparison concerns different ways of solving the same optimisation problem.

The experiments were run on an Intel Core i7-1370P laptop with 32~GB of physical RAM, Python~3.12 and Gurobi~12.0. Each run uses one solver thread and a 3,600~s time limit. 

For probability-model runs, a result is counted as proved only when the global gap closes within tolerance and its final plan passes the operational and exact reliability checks. A surrogate-model proof instead certifies optimality for that surrogate; its true chance feasibility is assessed separately. For CG, the pricing and column-completion certificates must also be complete. With final incumbent $\mathrm{UB}$ and valid lower bound $\mathrm{LB}$, the reported gap is $100(\mathrm{UB}-\mathrm{LB})/\mathrm{UB}$. A proved run contributes its elapsed time to an aggregate capped total; every timeout or memory failure contributes 3,600~s. Root gaps are $100(z^*-L_0)/z^*$ when the common optimum $z^*$ is known, where $L_0$ is the method's recorded root bound.

\subsection{Optimality certification and computational effort}
\label{subsec:compact-comparison}

Table~\ref{tab:exp-main} compares the three methods on the main panel. CG proves all 40 instances, Compact proves 17 and capped Enum proves 33. Compact proves all ten 40-customer, four-locker instances and seven of the ten 40-customer, six-locker instances, but none of the twenty 60-customer instances. CG therefore supplies 23 additional optimality certificates within the one-hour budget.

\begin{table}[t]
\centering
\caption{Algorithm performance on the main panel.}
\label{tab:exp-main}\label{tab:group-comparison}
\fontsize{9}{11}\selectfont
\setlength{\tabcolsep}{3pt}
\renewcommand{\arraystretch}{1.10}
\begin{tabular}{llrrrrr}
\toprule
$(|\mathcal C|,|\mathcal L|)$ & Method & Proved & \shortstack{Capped total\\(s)} & \shortstack{Peak RSS\\(GiB)} & \shortstack{Peak commit\\(GiB)} & \shortstack{Mean root\\gap (\%)} \\
\midrule
$(40,4)$ & Compact & 10/10 & 3,661.2 & 0.3 & 0.3 & 10.8 \\
 & Enum & 10/10 & 298.6 & 4.7 & 5.7 & 3.0 \\
 & CG & 10/10 & 148.6 & 1.3 & 1.6 & 3.0 \\
$(60,4)$ & Compact & 0/10 & 36,000.0 & 0.8 & 0.8 & 11.7 \\
 & Enum & 9/10 & 5,203.8 & 14.5 & 19.8 & 2.5 \\
 & CG & 10/10 & 745.8 & 4.6 & 6.1 & 2.5 \\
$(40,6)$ & Compact & 7/10 & 16,334.8 & 0.8 & 0.9 & 13.2 \\
 & Enum & 10/10 & 3,299.8 & 9.3 & 12.2 & 6.3 \\
 & CG & 10/10 & 3,213.8 & 9.7 & 12.9 & 6.3 \\
$(60,6)$ & Compact & 0/10 & 36,000.0 & 1.0 & 1.1 & 13.1 \\
 & Enum & 4/10 & 25,163.9 & 17.9 & 21.5 & 3.9 \\
 & CG & 10/10 & 5,680.3 & 16.3 & 19.9 & 3.9 \\
\midrule
All & Compact & 17/40 & 91,996.0 & 1.0 & 1.1 & 12.2 \\
 & Enum & 33/40 & 33,966.1 & 17.9 & 21.5 & 3.9 \\
 & \textbf{CG} & \textbf{40/40} & \textbf{9,788.4} & \textbf{16.3} & \textbf{19.9} & \textbf{3.9} \\
\bottomrule
\end{tabular}
\par\vspace{3pt}
\begin{minipage}{\linewidth}
\textit{Note:} Capped totals count each unproved run as 3,600~s; memory columns report the maximum over runs.
\end{minipage}
\end{table}

\begin{figure}[tbp]
\centering
\includegraphics[width=0.92\linewidth]{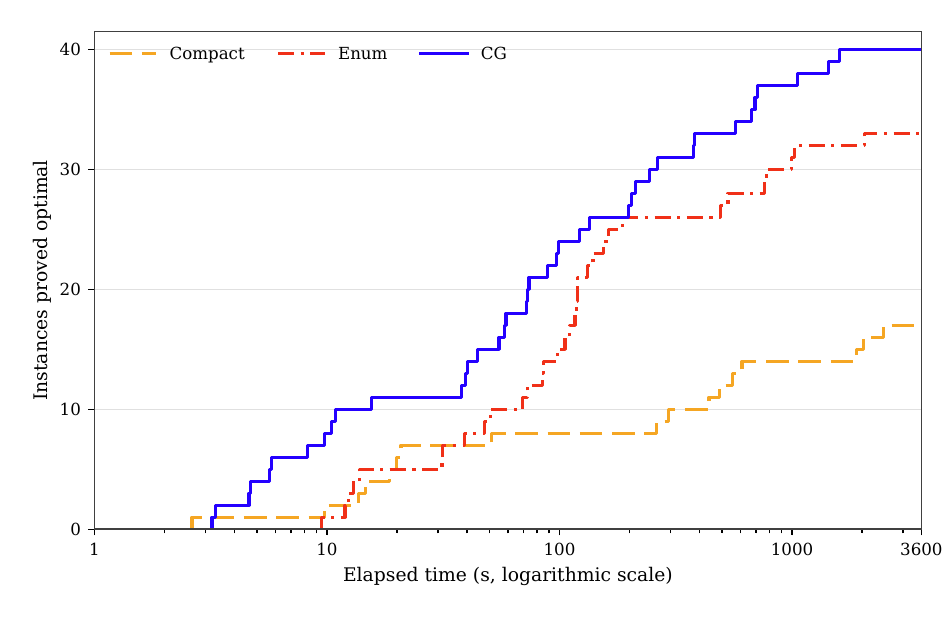}
\caption{Cumulative optimality certificates over all 40 main-panel instances.}
\label{fig:exp-proofs}
\end{figure}

CG reduces aggregate capped time from 91,996.0~s for Compact to 9,788.4~s, a reduction of 89.4\%. Of this difference, 90.0\% comes from the 23 instances that Compact cannot prove, whose runs stop at the 3,600~s limit, so the capped total understates Compact's time to proof. On the 17 instances that both methods prove, CG needs 1,015.0~s against 9,196.0~s for Compact and is faster on 14 of them, with a median speed-up of 4.7. Of the CG time, 80.0\% is spent in the final integer master and 14.8\% in column completion, whereas building the reliability menus takes only 6.9~s over the whole panel. Figure~\ref{fig:exp-proofs} shows that, from 3~s onwards, CG has proved more instances than Compact at every point in time. The principal improvement is certification: Compact already finds an optimal incumbent on 31 of the 40 instances, including 14 of its 23 timeouts. Obtaining a good delivery plan and proving that no better plan exists are therefore materially different tasks on this panel. The mean root gap is 12.2\% for Compact and 3.9\% for CG, consistent with the stronger route relaxation.

The computational gain requires additional memory. In the table, peak resident set size (RSS), defined as the maximum amount of process memory resident in physical RAM during a run, reaches 16.3~GiB for CG, compared with 1.0~GiB for Compact (1 GiB = $2^{30}$ bytes).
Relative to Enum, the capped-time reduction is 71.2\%, but this includes seven 3,600~s penalties for memory failures. On the 33 instances proved by both methods, total elapsed time is 6,599.6~s for CG and 8,766.1~s for Enum, a reduction of 24.7\%; CG is faster on 23 of these pairs and slower on ten. This matched comparison separates ordinary solution-time differences from the benefit of avoiding memory-cap failures.

\subsection{Column completion and assignment-level strengthening}
\label{subsec:completion-experiment}

Enum and CG use the same integer route master, but differ in the route pool they construct. Complete enumeration stores a mean of 1,991,991 route-and-deposit columns per main-panel instance, whereas CG stores 412,796 after reduced-cost completion, a reduction of 79.3\%. These counts exclude transient search labels. They show that the completion certificate discards a large fraction of route columns while preserving an optimal integer solution. The reduction in column count does not translate proportionally into peak RSS or solution time, because the subsequent integer solve also consumes memory and computing effort.

We assess the effect of the hull using the variant \emph{CG-agg}. It replaces Constraints~\eqref{eq:mp-hull-sum}--\eqref{eq:mp-hull-bound} with the aggregate link
\begin{equation}
 \sum_{i\in\mathcal I_{t\ell}}y_{i\ell}
 =\sum_{k\in\mathcal K_{t\ell}}k\,g_{t\ell k},
 \qquad t\in\mathcal T,\ \ell\in\mathcal L,
 \label{eq:exp-aggregate-link}
\end{equation}
while retaining the trajectory selection, route-level links, shared risk budget and certification procedure. Integer feasible plans are unchanged, but fractional assignments are linked to levels less tightly. This variant is used only for the route method.

\begin{table}[t]
\centering
\caption{Effect of the assignment-level hull on the route formulation.}
\label{tab:exp-hull}
\fontsize{9}{11}\selectfont
\setlength{\tabcolsep}{4pt}
\renewcommand{\arraystretch}{1.10}
\begin{tabular}{llrrr}
\toprule
$(|\mathcal C|,|\mathcal L|)$ & Method & \shortstack{Mean root\\gap (\%)} & \shortstack{Mean completed pool\\($10^3$ columns)} & \shortstack{Total time\\(s)} \\
\midrule
$(40,4)$ & CG-agg & 6.9 & 130.2 & 355.9 \\
 & CG & 3.0 & 41.9 & 148.6 \\
$(60,4)$ & CG-agg & 4.3 & 532.1 & 1,031.8 \\
 & CG & 2.5 & 169.9 & 745.8 \\
$(40,6)$ & CG-agg & 11.6 & 607.2 & 3,049.6 \\
 & CG & 6.3 & 354.5 & 3,213.8 \\
$(60,6)$ & CG-agg & 6.2 & 2,311.6 & 7,319.4 \\
 & CG & 3.9 & 1,084.9 & 5,680.3 \\
\midrule
All & CG-agg & 7.3 & 895.3 & 11,756.7 \\
 & CG & 3.9 & 412.8 & 9,788.4 \\
\bottomrule
\end{tabular}
\end{table}

Both CG and CG-agg prove all 40 instances. As Table~\ref{tab:exp-hull} shows, the hull reduces the mean root gap from 7.3\% to 3.9\% and the mean completed pool from 895,3 to 412,8 thousand columns. The mean completion threshold $U-L$ in constraint~\eqref{eq:mp-completion-cutoff} decreases from 55.5 to 32.4 objective units. This is consistent with the completion rule: a smaller certified gap excludes more columns before integer optimisation. Total computational time decreases by 16.7\%, from 11,756.7 to 9,788.4~s. The evidence supports stronger bounds and smaller completion pools. 

CG is faster on 35 of the 40 paired instances, but its aggregate time is 5.4\% higher in the 40-customer, six-locker group. The phase records explain this outcome: the hull reduces completion time from 779.0 to 368.1~s, while total integer work increases from 2,251.2 to 2,818.6~s. Integer work includes both incumbent construction and optimisation over the completed pool. Stronger relaxations and fewer columns therefore improve the intermediate bounds without guaranteeing a faster integer search on every instance. 

\subsection{Value of modelling joint locker reliability}
\label{subsec:exp-reliability-value}

This experiment asks whether simpler capacity models produce reliable plans, and what cost is associated with meeting the specified joint target. On the ten 40-customer, four-locker instances, \emph{EXACT} is the proved CG solution under the base setting. We compare it with five alternatives.

Myopic capacity model, labelled as \emph{MYOPIC},  ignores carry-over and imposes only $n_{t\ell}\le C_{\ell t}$ on each delivery day. Expected occupancy model (\emph{EXP}) accounts for mean occupancy but not its upper tail:
\begin{equation}
 \sum_{\substack{i:(i,\ell)\in\mathcal E\\ \delta_i\le h}}
 y_{i\ell}\Pr(D_i\ge h-\delta_i+1)\le C_{\ell h},
 \qquad \ell\in\mathcal L,\ h\in\mathcal H.
 \label{eq:exp-expected-occupancy}
\end{equation}
Both preserve the compact routing and operational assignment--visit links and remove the trajectory, level, hull and risk blocks.

\emph{SAA-50} and \emph{SAA-200} use the sampled arc formulation described in Appendix~\ref{app:saa}, with $S=50$ or $200$ equiprobable scenarios. Scenario occupancy is generated from the same base IID law, with zero background inventory. At most $\lfloor\varepsilon S\rfloor$ scenarios may violate any locker checkpoint. Thus the sampled violation budgets are 2/50 and 10/200. The tight scenario-specific big-$M$ constants are used, without mixing inequalities. Three training-sample replications are solved at each size and instance. Note that the comparison with SAA has two aspects: the reliability of the plans, which depends only on the model, and the computing time, which depends on both the model and the algorithm, because SAA is solved by direct arc-based mixed-integer optimisation and EXACT by CG. 

Finally, equal risk allocation, denoted as \emph{EQUAL}, allocates an equal violation budget $\varepsilon/|\mathcal L|$ to each locker. Its menu is restricted to trajectories satisfying
\begin{equation}
 P_\ell(\bn_\ell)\ge 1-\varepsilon/|\mathcal L|,
 \qquad \ell\in\mathcal L.
 \label{eq:exp-EQUAL}
\end{equation}
The union bound makes these restrictions sufficient for joint feasibility, but they limit how risk can be distributed between lockers. EQUAL is solved by CG; MYOPIC, EXP and SAA are solved by Gurobi using their corresponding arc formulations and the common time budget. A timeout contributes its best available incumbent, with its proof status retained.

Every saved plan, including every surrogate plan, has total routing and assignment cost $z$ and assignment vector $y$. It is evaluated under the specified population law using
\begin{equation}
 p_{\mathrm{viol}}(y)=1-\prod_{\ell\in\mathcal L}
 P_\ell\!\left(\bn_\ell(y)\right),
 \qquad
 \Delta_z=100\,\frac{z-z^*_{\mathrm{EXACT}}}{z^*_{\mathrm{EXACT}}}.
 \label{eq:exp-evaluation}
\end{equation}
Reported mean cost differences average these paired percentages over the relevant instance--sample observations. The probabilities are evaluated as exact rationals using the reliability calculation of Section~\ref{subsec:cp-dp}. A plan is truly feasible if $p_{\mathrm{viol}}(y)\le\varepsilon$; $\Delta_z$ uses the exact optimum for the same instance and parameter setting. For SAA, an additional 10,000-scenario evaluation provides a Monte Carlo check. All 60 exact violation probabilities lie in the corresponding recorded 95\% Wilson intervals, with maximum absolute Monte Carlo discrepancy 0.31 percentage points. Exact evaluation is the feasibility criterion; the simulation checks its numerical implementation.

\begin{table}[t]
\centering
\caption{Cost and true joint reliability of plans from alternative capacity models.}
\label{tab:exp-reliability}
\fontsize{9}{11}\selectfont
\setlength{\tabcolsep}{2pt}
\renewcommand{\arraystretch}{1.10}
\begin{tabular}{lrrrrrrr}
\toprule
Plan & \shortstack{Own-model\\proofs} & \shortstack{Truly\\feasible} & \shortstack{Mean\\violation (\%)} & \shortstack{Violation\\range (\%)} & \shortstack{Mean $\Delta_z$ (\%)\\all plans} & \shortstack{Mean $\Delta_z$ (\%)\\feasible plans} & \shortstack{Mean capped\\time (s)} \\
\midrule
\multicolumn{8}{l}{(a) Base capacity: five physical compartments; $\varepsilon=0.05$} \\
MYOPIC & 10/10 & 2/10 & 32.8 & 0.0--87.1 & -0.3 & 0.0 & 4.3 \\
EXP & 10/10 & 4/10 & 14.8 & 0.0--43.4 & -0.2 & 0.0 & 65.8 \\
SAA-50 & 25/30 & 25/30 & 2.9 & 0.0--7.2 & 0.0 & 0.0 & 868.3 \\
SAA-200 & 12/30 & 28/30 & 2.7 & 0.0--6.5 & 0.0 & 0.0 & 2,382.9 \\
EQUAL & 10/10 & 10/10 & 1.1 & 0.0--2.2 & 0.2 & 0.2 & 21.2 \\
EXACT & 10/10 & 10/10 & 2.5 & 0.0--4.9 & 0.0 & 0.0 & 14.9 \\
\midrule
\multicolumn{8}{l}{(b) Tight capacity: four physical compartments; $\varepsilon=0.05$} \\
MYOPIC & 10/10 & 1/10 & 53.5 & 3.8--92.9 & -1.5 & 0.0 & 4.2 \\
EXP & 10/10 & 2/10 & 22.0 & 3.8--41.4 & -0.9 & 0.0 & 120.4 \\
EXACT & 10/10 & 10/10 & 3.6 & 2.8--5.0 & 0.0 & 0.0 & 38.4 \\
\bottomrule
\end{tabular}
\par\vspace{3pt}
\begin{minipage}{\linewidth}
\textit{Note:} SAA rows include three samples per instance; $\Delta_z$ is the cost change relative to the EXACT optimum of the same instance and panel.
\end{minipage}
\end{table}

\begin{figure}[tbp]
\centering
\includegraphics[width=0.97\linewidth]{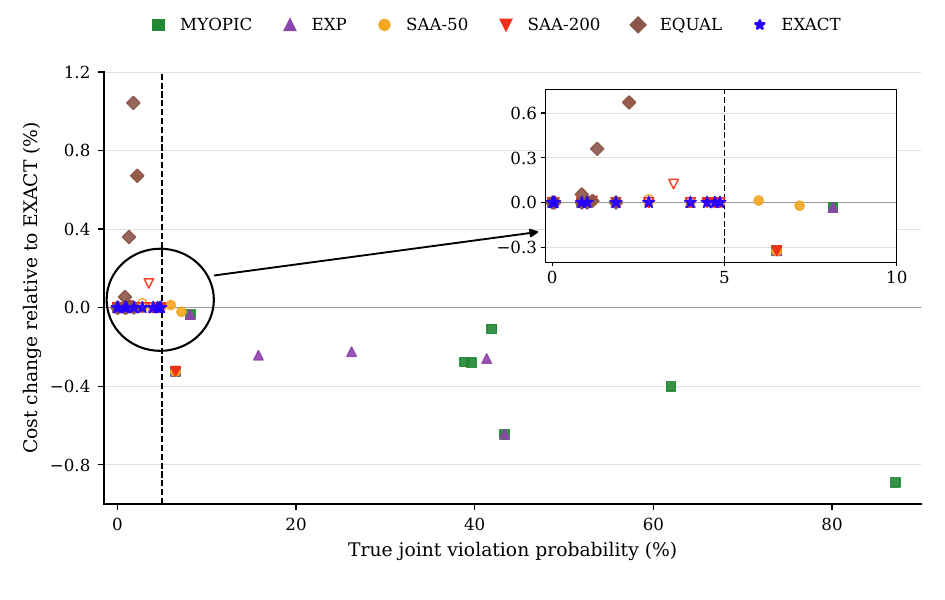}
\caption{Cost change and true violation probability of each base-capacity plan. The dashed line marks $\varepsilon = 5\%$; hollow markers are incumbents of timed-out runs.}
\label{fig:exp-risk-cost}
\end{figure}

Table~\ref{tab:exp-reliability} shows that omitting stochastic carry-over can substantially reduce reliability despite small apparent cost savings. MYOPIC and EXP meet the true target on only two and four of ten instances. Their mean violation probabilities are 32.8\% and 14.8\%, although their mean paired relative cost differences are only $-0.3\%$ and $-0.2\%$.  Figure~\ref{fig:exp-risk-cost} shows that MYOPIC and EXP often yield small apparent cost savings at violation probabilities above 5\%. SAA plans have costs close to EXACT, but some also exceed the target. EQUAL satisfies the reliability requirement with a modest average cost premium, whereas EXACT provides the minimum-cost feasible benchmark. A negative cost difference above the 5\% threshold is not a saving attainable within the specified service requirement.

SAA meets the true target in 25/30 observations with 50 scenarios and 28/30 with 200 scenarios. The fact that both mean violation probabilities are below 5\% does not make every selected plan feasible. All seven violating SAA plans are proved optimal for their sampled problems, so their violations are not caused by interrupted optimisation. 

With the implementations compared here, SAA requires more computing time: five SAA-50 runs and eighteen SAA-200 runs reach the time limit. SAA uses direct arc-based mixed-integer optimisation whereas EXACT uses CG, so this timing comparison combines formulation and algorithmic effects. EQUAL is feasible in every case, but its mean paired relative cost premium is 0.2\%; it ties EXACT on five instances and is more expensive on five. The shared risk budget therefore avoids some conservatism, with a modest observed cost benefit.

A tighter-capacity extension repeats MYOPIC, EXP and EXACT on the same ten instances with four physical compartments per locker, keeping reservations unchanged. All thirty runs prove their own models. EXACT meets the joint requirement in all ten cases, compared with one for MYOPIC and two for EXP. Their mean violation probabilities rise to 53.5\% and 22.0\%, for mean apparent cost reductions of 1.5\% and 0.9\% relative to the matching tight-capacity optimum. The stronger reliability losses under scarce capacity reinforce the value of representing carry-over uncertainty. 

\subsection{Sensitivity to risk tolerance, capacity and pickup behaviour}
\label{subsec:exp-sensitivity}

The sensitivity panel contains \texttt{n40w20l4\_1--3} and \texttt{n40w100l4\_1--3}. We change one factor at a time: $\varepsilon\in\{0.01,0.05,0.10,0.20\}$; physical-capacity multipliers in $\{0.75,1,1.25,1.50\}$; and fast, base and slow dwell laws $(0.80,0.15,0.05)$, $(0.60,0.30,0.10)$ and $(0.40,0.35,0.25)$, respectively.  All 48 nonbase runs prove optimality; the six base solutions are reused.

\begin{figure}[tbp]
\centering
\includegraphics[width=0.95\linewidth]{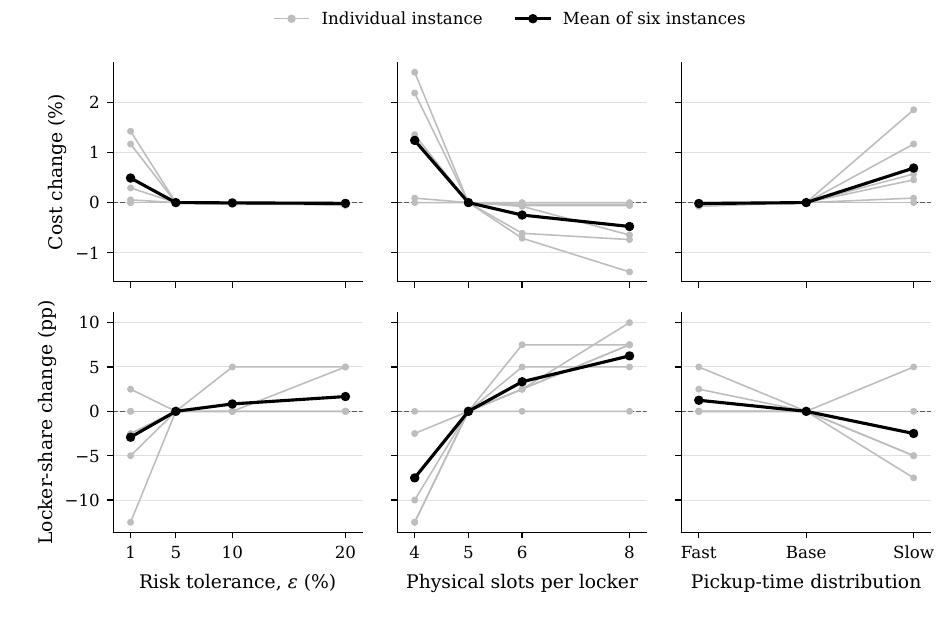}
\caption{Change in optimal cost and locker share relative to each instance's base solution, varying one parameter at a time.}
\label{fig:exp-sensitivity}
\end{figure}

Figure~\ref{fig:exp-sensitivity} shows changes in optimal cost and locker share relative to each instance's base solution. Bold curves represent six-instance means, while thin curves show the individual responses. Increasing risk tolerance beyond 5\% yields little additional cost reduction. Greater physical capacity lowers mean cost and increases mean locker share, whereas slower pickup has the opposite average effects. Faster pickup limits carry-over occupancy and preserves capacity for subsequent deposits. The individual curves show that locker use need not change monotonically, reflecting joint adjustments in routing and assignment decisions.

\begin{table}[t]
\centering
\caption{Sensitivity of optimal plans and computational effort.}
\label{tab:exp-sensitivity}
\fontsize{9}{11}\selectfont
\setlength{\tabcolsep}{4pt}
\renewcommand{\arraystretch}{1.10}
\begin{tabular}{lrrrrr}
\toprule
Setting & \shortstack{Mean optimal\\cost} & \shortstack{Mean locker\\share (\%)} & \shortstack{Mean total\\menu size} & \shortstack{Mean time\\(s)} & \shortstack{Mean risk-budget\\use (\%)} \\
\midrule
\multicolumn{6}{l}{Risk tolerance $\varepsilon$} \\
$0.01$ & 587.0 & 39.6 & 195.3 & 49.8 & 60.8 \\
$0.05$ & 584.2 & 42.5 & 244.2 & 21.3 & 44.9 \\
$0.10$ & 584.1 & 43.3 & 282.0 & 29.8 & 30.8 \\
$0.20$ & 584.1 & 44.2 & 324.5 & 46.8 & 28.0 \\
\midrule
\multicolumn{6}{l}{Physical compartments $\overline C_\ell$} \\
4 & 591.3 & 35.0 & 135.5 & 58.5 & 68.1 \\
6 & 582.8 & 45.8 & 388.2 & 30.2 & 33.8 \\
8 & 581.5 & 48.8 & 696.5 & 20.3 & 4.1 \\
\midrule
\multicolumn{6}{l}{Pickup-time distribution} \\
Fast & 584.1 & 43.8 & 324.5 & 20.7 & 23.6 \\
Slow & 588.1 & 40.0 & 181.0 & 56.7 & 43.0 \\
\bottomrule
\end{tabular}
\par\vspace{3pt}
\begin{minipage}{\linewidth}
\textit{Note:} The base setting ($\varepsilon = 0.05$, five compartments, base pickup law) appears only in the first panel. Risk-budget use is the share of the logarithmic risk budget $R$ that a plan consumes.
\end{minipage}
\end{table}

Table~\ref{tab:exp-sensitivity} reports the six-instance means of optimal cost, locker share, total menu size and solution time. Locker share, $\sum_{(i,\ell)\in\mathcal E}y_{i\ell}/|\mathcal C|$, is the percentage of customers assigned to lockers. Total menu size, $\sum_{\ell\in\mathcal L}|\mathcal N_\ell|$, counts the candidate deposit trajectories retained across all lockers.

Increasing $\varepsilon$ from 0.01 to 0.05 reduces mean cost from 587.0 to 584.2, but increasing it further to 0.20 reduces mean cost only to 584.1. The additional flexibility has diminishing value on this panel, while mean locker share rises from 39.6\% to 44.2\% between the two extremes. Expanding physical capacity from four to eight compartments reduces mean cost from 591.3 to 581.5 and increases mean locker share from 35.0\% to 48.8\%. Faster collection also creates capacity for later deposits: mean cost is 584.1 under the fast law and 588.1 under the slow law, while mean locker share decreases from 43.8\% to 40.0\%. These results reflect average effects. In every instance, the optimal cost stays the same or decreases when locker capacity increases, the risk limit is relaxed, or customers collect their parcels faster. However, these changes do not necessarily increase the share of customers served through lockers. For example, on \texttt{n40w100l4\_3}, changing from the base to the slow law increases locker share from 40\% to 45\% while increasing cost from 553.3 to 555.8. Joint route and assignment choices can change which lockers are useful even when the overall problem becomes more restrictive.

The logarithmic risk budget does not need to be fully utilized. For the ten base EXACT plans in the modelling comparison, mean utilisation
$\sum_\ell[-\log P_\ell(\bn_\ell)]/R$ is 49.1\%, and only two exceed 90\%. Discrete deposits, eligibility and routing costs can make additional risk-taking unprofitable or unavailable. Computing time is similarly nonmonotone: changing a parameter modifies the menus, the relaxation and the completed integer problem, so a less restrictive feasible set does not necessarily yield a faster proof.

\subsection{Computational limits}
\label{subsec:exp-limits}

To examine the method's computational limits, we increase the number of lockers to eight or ten while keeping the number of customers at 60 and all other parameters at their base values. Table~\ref{tab:exp-limits} reports all twelve cases by window class and locker count.  CG proves four instances, all in the narrow-window class, whereas Compact proves none. Neither method proves any of the six wide-window instances.

\begin{table}[t]
\centering
\caption{Performance on the larger-locker limits panel.}
\label{tab:exp-limits}
\fontsize{9}{11}\selectfont
\setlength{\tabcolsep}{2.5pt}
\renewcommand{\arraystretch}{1.10}
\begin{tabular}{rrrrrrrr}
\toprule
$|\mathcal L|$ & $w$ & \shortstack{Compact\\proved} & \shortstack{CG\\proved} & \shortstack{Compact mean\\final gap (\%)} & \shortstack{CG mean\\final gap (\%)} & \shortstack{CG mean pool\\($10^6$ columns)} & \shortstack{CG peak RSS\\(GiB)} \\
\midrule
8 & 20 & 0/3 & 2/3 & 2.4 & 0.1 & 2.0 & 17.1 \\
8 & 100 & 0/3 & 0/3 & 4.8 & 4.0 & 4.5 & 21.8 \\
10 & 20 & 0/3 & 2/3 & 2.7 & 1.2 & 2.6 & 20.7 \\
10 & 100 & 0/3 & 0/3 & 4.3 & 6.0 & 7.9 & 21.1 \\
\midrule
All & --- & 0/12 & 4/12 & 3.6 & 2.8 & 4.2 & 21.8 \\
\bottomrule
\end{tabular}
\end{table}

All twelve CG runs complete pricing and reduced-cost column completion. The eight timeouts occur during integer optimisation; their completed pools are available, but the remaining integer gap cannot be closed within the budget. Across the panel, the mean completed pool contains 4.2 million columns. The larger completed pools accompany the increase in available lockers and routing alternatives. This identifies the completed-pool optimisation stage as the observed limitation, rather than a failure to finish pricing.

The mean final gap is 2.8\% for CG and 3.6\% for Compact over all twelve instances. On the eight cases that CG also leaves unproved, the means are much closer, 4.2\% and 4.3\%. CG has the larger gap on four wide-window cases. Peak CG RSS memory reaches 21.8~GiB. Thus CG extends the set of instances that can be certified under the tested conditions, while the harder cases show that reduced-cost completion does not eliminate the memory and combinatorial burden of the final integer problem.

\FloatBarrier

\section{Conclusions}
\label{sec:conclusions}

This paper has studied the multi-period vehicle routing problem with lockers and stochastic pickup times, in which uncertain collection times couple the locker capacity of successive delivery days. Under unit demands, a common independent dwell-time law and initially empty lockers, the daily deposit counts are sufficient statistics for the complete occupancy reliability of each locker, and the joint reliability factorises across lockers. A finite cohort dynamic program evaluates these probabilities exactly, and a logarithmic transformation represents the joint chance constraint by a single linear risk budget over precomputed trajectory menus. This yields a compact formulation of the chance-constrained problem and an equivalent route-based formulation whose columns carry complete locker deposits; both retain individual customer assignments and share an assignment-level convex-hull strengthening. 

The exact solution approach combines column generation with a valid full-model dual bound, reduced-cost column completion and integer optimisation. Because the pickup uncertainty is confined to the master problem, the pricing problem is a deterministic resource-constrained shortest-path problem. Reduced-cost completion guarantees that the final integer solve returns an optimal solution. It discards only columns whose reduced cost exceeds the gap between the cost of a verified incumbent and the lower bound; no such column can appear in a solution at least as good as the incumbent, so the completed pool always contains an optimal solution. Exact rational reliability checks further ensure that the returned solution satisfies the original joint chance constraint.

On the reported panel of 40 instances, the route-based method certifies all optima within the stated tolerances, compared with 17 for direct optimisation of the compact formulation, and reduces the aggregate capped computing time by 89.4\%; the gain is accompanied by higher memory use and is not uniform across instances. Furthermore, model comparisons show that ignoring stochastic carry-over or constraining only expected occupancy can cause substantial reliability losses for small apparent cost savings, particularly when capacity is scarce. Sensitivity analyses show that greater capacity and faster pickup reduce mean cost and increase mean locker use, while relaxing risk tolerance offers diminishing cost benefits at the base capacity. Finally, the larger-locker stress tests identify integer optimisation over the completed column pools as the main observed computational bottleneck.

Several directions remain open. The exact representation relies on exchangeable parcels and independent lockers. Day- or locker-dependent dwell laws and known initial inventories are covered by the present method, and finitely many customer types can be handled by type-indexed trajectories at an increased menu size, but statistically dependent pickup times require the sample-based formulation and lose the separable risk budget. The computational comparison under the common independent dwell law shows that simplified capacity models and finite SAA samples can yield plans that violate the prescribed joint target. Further experiments with dependent or heterogeneous pickup times would assess the sampled formulation beyond the assumptions used in the present study. On the algorithmic side, the memory requirements of integer optimisation over the completed pool and the growth of the trajectory menus with the number of delivery days are the main obstacles to larger locker networks, and stronger valid inequalities for the fractional level structure of the master problem, together with an evaluation of selective branching, are natural next steps.

\FloatBarrier

\clearpage
\appendix
\renewcommand{\thetable}{A\arabic{table}}
\renewcommand{\theHtable}{A\arabic{table}}
\setcounter{table}{0}
\section*{Appendix}

\section{Main notation}
\label{app:notation}

Table~\ref{tab:notation} collects the main symbols used in the probability formulation, the route-based method and the sample-based formulation of Appendix~\ref{app:saa}. Delivery days $t$ and capacity checkpoints $h$ play different roles: the checkpoints also cover the occupancy tail after the last delivery day.

\begingroup
\small
\singlespacing
\renewcommand{\arraystretch}{1.3}
\begin{longtable}{@{}p{0.27\textwidth}p{0.69\textwidth}@{}}
\caption{Main notation, grouped by sets, parameters and variables.}
\label{tab:notation}\\
\toprule
Symbol & Definition \\
\midrule
\endfirsthead
\caption[]{Main notation (continued).}\\
\toprule
Symbol & Definition \\
\midrule
\endhead
\midrule
\multicolumn{2}{r}{Continued on the next page}\\
\endfoot
\bottomrule
\endlastfoot
\multicolumn{2}{l}{\textbf{Sets and indices}}\\
$\mathcal T,\mathcal H$ & Delivery days $\{1,\ldots,T\}$ and capacity checkpoints $\{1,\ldots,H\}$, $H\ge T+D^{\max}-1$.\\
$\mathcal C,\mathcal C_t$ & Customers and the cohort with prescribed delivery day $t$.\\
$\mathcal L,\mathcal L_i$ & Lockers and the lockers eligible for customer $i$.\\
$\mathcal E,\mathcal I_{t\ell}$ & Eligible customer--locker pairs and the day-$t$ customers eligible for locker $\ell$.\\
$\mathcal V_t,\mathcal A_t$ & Nodes and arcs of the day-$t$ routing graph; node $0$ is the depot.\\
$\Gamma_t^+(v),\Gamma_t^-(v)$ & Successors and predecessors of node $v$ in the day-$t$ graph.\\
$\mathcal N_\ell$ & Menu of admissible deposit trajectories of locker $\ell$.\\
$\mathcal K_{t\ell}$ & Deposit levels $\{0,\ldots,K_{t\ell}\}$ of locker $\ell$ on day $t$.\\
$\mathcal R_t,\mathcal R'_t$ & Complete and restricted sets of day-$t$ route-and-deposit columns.\\
$\mathcal C_r,\mathcal L_r$ & Home customers and lockers visited by column $r$.\\
$\Omega$ & Scenario set of the sample-based formulation (Appendix~\ref{app:saa}).\\
\addlinespace
\multicolumn{2}{l}{\textbf{Parameters}}\\
$\delta_i,q_i$ & Prescribed delivery day and parcel demand of customer $i$; $q_i=1$.\\
$Q,\overline K_t$ & Vehicle capacity and valid bound $\overline K_t=|\mathcal C_t|$ on the number of routes on day $t$.\\
$c_{ij},\theta_{ij}$ & Traversal cost and travel time of arc $(i,j)$.\\
$[a_v,b_v],\sigma_v$ & Service-start window and service duration of node $v$.\\
$f_{i\ell}$ & Cost of assigning customer $i$ to locker $\ell$.\\
$\overline C_\ell,r_{\ell h}$ & Physical compartments of locker $\ell$ and compartments known to be unavailable at checkpoint $h$.\\
$C_{\ell h}$ & Effective capacity $\overline C_\ell-r_{\ell h}$ available to the modelled parcels.\\
$D_i,D^{\max},p_d$ & Dwell time of parcel $i$, its maximum value and the probability $\Pr(D_i=d)$.\\
$\varepsilon,R$ & Joint violation tolerance and risk budget $R=-\log(1-\varepsilon)$.\\
$K_{t\ell}$ & Upper bound on the day-$t$ deposit at locker $\ell$.\\
$P_\ell(\bn),\rho_{\ell\bn}$ & All-checkpoint reliability of trajectory $\bn$ at locker $\ell$ and its risk coefficient $-\log P_\ell(\bn)$.\\
$q(\bmm\mid n),F_t(\bs)$ & Multinomial split probability and surviving mass of occupancy state $\bs$ before cohort $t$.\\
$M^{\mathrm{time}}_{ij}$ & Time-relaxation constant of arc $(i,j)$ in the compact formulation.\\
$k_{\ell r},c_r$ & Deposit of column $r$ at locker $\ell$ and traversal cost of column $r$.\\
$a_{ir},b_{\ell kr}$ & Indicators that column $r$ serves customer $i$ at home or deposits level $k$ at locker $\ell$.\\
$\pi^\omega,\eta^\omega_{i\ell h},B^\omega_{\ell h},M^\omega_{\ell h}$ & Scenario probability, realised occupancy indicator, background occupancy and big-$M$ constant in Appendix~\ref{app:saa}.\\
\addlinespace
\multicolumn{2}{l}{\textbf{Decision variables and algorithmic quantities}}\\
$x_{tij}$ & Binary use of arc $(i,j)$ on day $t$.\\
$w_{t\ell}$ & Binary non-empty visit to locker $\ell$ on day $t$.\\
$y_{i\ell}$ & Binary assignment of customer $i$ to locker $\ell$.\\
$\varphi_{tij},\tau_{tv}$ & Remaining vehicle load on an arc and service-start time at a non-depot node.\\
$n_{t\ell},\bn_\ell$ & Deposit count of locker $\ell$ on day $t$ and its trajectory.\\
$\nu_{\ell\bn}$ & Binary selection of trajectory $\bn$ at locker $\ell$.\\
$g_{t\ell k}$ & Deposit-level indicator, declared continuous because trajectory selection implies its integrality.\\
$\yhat_{i\ell}^{\,k}$ & Continuous copy of assignment $(i,\ell)$ linked to positive deposit level $k$.\\
$\lambda_r$ & Binary selection of route-and-deposit column $r$.\\
$z^\omega$ & Binary violation indicator of scenario $\omega$ in Appendix~\ref{app:saa}.\\
$\alpha_i,\beta_{t\ell k}$ & Dual multipliers of the customer coverage and route--level linking rows.\\
$\cbar_r,\Delta_t$ & Reduced cost of column $r$ and minimum reduced cost of day-$t$ pricing.\\
$U,L$ & Verified incumbent cost and valid full-model lower bound.\\
$\psi_m,s_j$ & Sign-compatible multiplier of master row $m$ and reduced-cost residual of explicit variable $v_j$.\\
\end{longtable}
\endgroup

\FloatBarrier

\section{Sample-average-approximation formulation}
\label{app:saa}

This appendix records a sample-based formulation of the MP-VRPL-SPT for settings in which Assumption (A2) or (A3) does not hold, for instance because pickup times are statistically dependent, customer- or locker-specific, or continuous, or because the lockers contain an uncertain initial inventory. It retains the unit parcel demands of (A1). The computational study in Section~\ref{subsec:exp-reliability-value} evaluates this sampled formulation under the common independent dwell law as a benchmark against the probability formulation; dependent and heterogeneous pickup distributions are outside the present experiments.

\paragraph{General joint chance constraint.}
Let $\xi$ denote the random vector that determines locker occupancy: the dwell time $D_{i\ell}(\xi)$ of parcel $i$ if it is deposited at locker $\ell$, and the background occupancy $B_{\ell h}(\xi)\ge0$ of locker $\ell$ at checkpoint $h$ generated by parcels outside the modelled population. Define the realised occupancy indicator
\begin{equation}
 \eta_{i\ell h}(\xi)=\ind\{\delta_i\le h<\delta_i+D_{i\ell}(\xi)\},
 \qquad (i,\ell)\in\mathcal E,\ h\in\mathcal H,
 \label{eq:saa-indicator}
\end{equation}
which equals one if the parcel of customer $i$, deposited at locker $\ell$ on day $\delta_i$, still occupies a compartment at checkpoint $h$. The joint chance constraint reads
\begin{equation}
 \Pr\!\left(B_{\ell h}(\xi)+\sum_{i\in\mathcal I_\ell}\eta_{i\ell h}(\xi)\,y_{i\ell}\le C_{\ell h},\quad
 \forall\ell\in\mathcal L,\ \forall h\in\mathcal H\right)\ge1-\varepsilon,
 \label{eq:saa-chance}
\end{equation}
where $\mathcal I_\ell=\{i:(i,\ell)\in\mathcal E\}$. No assumption is made on the joint distribution of $\xi$. Under (A1)--(A3), $B_{\ell h}\equiv0$ and $D_{i\ell}(\xi)=D_i$, so constraint~\eqref{eq:saa-chance} reduces to constraint~\eqref{eq:cp-chance}.

\paragraph{Sampled formulation.}
Let $\Omega=\{1,\ldots,S\}$ index a sample of scenarios $\xi^1,\ldots,\xi^S$ with probabilities $\pi^\omega>0$, $\sum_{\omega\in\Omega}\pi^\omega=1$, typically $\pi^\omega=1/S$. Write $\eta^\omega_{i\ell h}=\eta_{i\ell h}(\xi^\omega)$ and $B^\omega_{\ell h}=B_{\ell h}(\xi^\omega)$. The binary variable $z^\omega$ equals one if the capacity constraints may be violated in scenario $\omega$. The sample average approximation of constraint~\eqref{eq:saa-chance} is
\begin{subequations}\label{eq:saa}
\begin{align}
 &B^\omega_{\ell h}+\sum_{i\in\mathcal I_\ell}\eta^\omega_{i\ell h}\,y_{i\ell}
 \le C_{\ell h}+M^\omega_{\ell h}z^\omega
 &&\ell\in\mathcal L,\ h\in\mathcal H,\ \omega\in\Omega,\label{eq:saa-bigM}\\
 &\sum_{\omega\in\Omega}\pi^\omega z^\omega\le\varepsilon,
 &&\label{eq:saa-budget}\\
 &z^\omega\in\{0,1\}
 &&\omega\in\Omega,\label{eq:saa-domain}
\end{align}
\end{subequations}
with the tight constants $M^\omega_{\ell h}=\max\{0,\,B^\omega_{\ell h}+\sum_{i\in\mathcal I_\ell}\eta^\omega_{i\ell h}-C_{\ell h}\}$. A scenario with $B^\omega_{\ell h}>C_{\ell h}$ for some $(\ell,h)$ is forced to $z^\omega=1$. The sampled MP-VRPL-SPT minimises objective~\eqref{eq:cp-obj} subject to the routing and linking constraints~\eqref{eq:cp-home-out}--\eqref{eq:cp-two-cycle}, the sampled block~\eqref{eq:saa}, and the domains of constraint~\eqref{eq:cp-domains} restricted to $x$, $w$, $y$ and $\tau$; the load-flow bounds in constraint~\eqref{eq:cp-flow-bound} are retained. The trajectory, level, hull and risk constraints~\eqref{eq:cp-menu-select}--\eqref{eq:cp-risk} are dropped; Constraints~\eqref{eq:cp-locker-load}--\eqref{eq:cp-activation} then carry the operational link between assignments and visits.

\paragraph{Properties and relation to the probability formulation.}
The sampled formulation is general: any joint distribution of dwell times and background occupancy that can be sampled, including correlation across parcels, heterogeneous or locker-dependent dwell laws, continuous dwell times discretised to the checkpoints, and random initial inventories, enters only through the realised coefficients $\eta^\omega_{i\ell h}$ and $B^\omega_{\ell h}$. Three qualifications apply. First, formulation~\eqref{eq:saa} approximates constraint~\eqref{eq:saa-chance}: its feasible set depends on the sample, and the statistical guarantees of \citet{luedtke2008sample} and \citet{pagnoncelli2009sample} relate the sampled violation budget and the sample size to the true reliability of the resulting plan. Even under (A1)--(A3), the sampled formulation and formulation~\eqref{eq:cp-milp}--\eqref{eq:cp-domains} are different optimisation problems whose optimal values can differ in either direction for a finite sample, so their selected plans must be evaluated under the specified population distribution. Under the common independent dwell law, joint violation probabilities can be calculated exactly; independent Monte Carlo evaluation provides an additional numerical check, as in Section~\ref{subsec:exp-reliability-value}. Second, in a realised scenario the customers are no longer exchangeable, since $\eta^\omega_{i\ell h}$ depends on $i$; the sampled problem can therefore exploit the identities of customers with favourable sampled dwell times, and the count representation of Section~\ref{subsec:cp-count} does not apply. For the same reason, route-and-deposit columns that carry counts only do not determine reliability, so the pricing separation of Section~\ref{sec:mp-method} does not carry over directly, and the sampled formulation is intended for a general-purpose solver. Third, the big-$M$ rows~\eqref{eq:saa-bigM} yield weak linear relaxations; they can be strengthened by the mixing inequalities of \citet{luedtke2010integer} and \citet{kucukyavuz2012mixing}, which apply to each $(\ell,h)$ pair with the scenario-dependent right-hand sides $C_{\ell h}-B^\omega_{\ell h}$.

\FloatBarrier

\FloatBarrier

\FloatBarrier
\section*{Acknowledgments}
This work was supported by the European Commission and Swedish Energy Agency through the project E-Laas (Energy optimal urban Logistics As A Service). 

\setlength{\bibsep}{3pt}
\bibliographystyle{apalike}
\bibliography{references}
\end{document}